\documentclass[ASNA,onecolumn]{USG}

\usepackage{anyfontsize}
\usepackage{colortbl}
\usepackage{steinmetz}
\usepackage{algorithmicx}
\usepackage{enumitem}
\usepackage{subcaption}
\usepackage{booktabs}
\usepackage{bm}
\usepackage{multirow}
\usepackage{makecell}
\usepackage{capt-of}
\usepackage{tikz}

\graphicspath{{./figure/}{./images/}}

\articletype{RESEARCH ARTICLE}%

\received{}
\revised{}
\accepted{}
\journal{Preprint. Under review.}
\volume{0}
\copyyear{2026}
\startpage{1}
\articledoi{10.1002/0000}

\makeatletter
\@ifpackageloaded{latexml}{
  \def\state#1{#1}
  \def\orgdiv#1{#1}
  \def\orgname#1{#1}
  \def\orgaddress#1{#1}
  \def\country#1{#1}
  \def\email#1{\texttt{#1}}
  \def\abbr#1{}
  \def\copyyear#1{}
  \def\startpage#1{}
  \def\articledoi#1{}
  \def\corres#1{}
}{}
\makeatother

\begin{document}
\title{Numerical Penalty Method for Noncooperative Multi-Agent Generalized Nash Differential Game}
%\subtitle{Subtitle}
%\subtranstitle{trans-subtitle}
\author[1,2]{Feni Isdaryani}
\author[1]{Kangyu Lin}
\author[1]{Toshiyuki Ohtsuka}

%\authormark{TAYLOR \textsc{et al.}}
%\titlemark{PLEASE INSERT YOUR ARTICLE TITLE HERE}

\address[1]{\orgdiv{Graduate School of Informatics}, \orgname{Kyoto University}, \orgaddress{\state{Kyoto}, \country{Japan}}}

\address[2]{\orgdiv{Department of Electrical Engineering}, \orgname{Politeknik Negeri Bandung}, \orgaddress{\state{Bandung}, \country{Indonesia}}}

\corres{Feni Isdaryani  (\email{i-feni@sys.i.kyoto-u.ac.jp})}

%\presentaddress{This is sample for present address text this is sample for present address text.}


\abstract[ABSTRACT]{This paper presents a new numerical approach to solve generalized Nash differential game (GNDG) problems for a noncooperative multi-agent system with a shared constraint, in which each agent's feasible strategy set depends on the other agents' strategies. First, we reformulate the original GNDG as a differential complementarity system using the minimum principle. We then propose a D-gap penalty method to reduce the differential complementarity system into a standard nonlinear programming (NLP) problem by penalizing the complementarity conditions.
The proposed method is compatible with an off-the-shelf NLP solver, reducing the computational burden of solving coupled constrained optimal control problems.
We design a target-attacker-defender (TAD) differential game in which agents aim to optimize their individual payoff, i.e., evasion, capture, and protection, while satisfying shared constraints. In particular, the defender uses a line-of-sight-based payoff to intercept the attacker and protect the target. Moreover, we impose the OR-type capture conditions as constraints rather than embedded in the objective function, allowing the capture or interception logic to be enforced directly.
We compare the proposed D-gap penalty method with the iterative best response method for solving TAD differential game problems.
The numerical results demonstrate that the proposed method yields smaller optimality residuals, generates accurate terminal capture conditions, and achieves shorter computation time.}

\abbr{OCP, optimal control problem; NLP, nonlinear programming; GNDG, generalized Nash differential game; DCS, differential complementarity system.}

%\openaccessstatement

\maketitle
%\afterpage{\aftergroup\restoregeometry}

%\onecolumn

\section{Introduction}\label{sec1}

Differential games model interactions among multiple decision makers with possibly conflicting objectives.
The most well-known solution concept is the Nash equilibrium (NE), in which no agent can reduce its cost by unilaterally changing its strategy while the strategies of the others are kept fixed \cite{basar_1999_dynamic_noncooperative_game}.
In noncooperative differential games, this equilibrium can be interpreted as the solution of a set of coupled optimal control problems (OCPs), where each agent solves an individual OCP whose objective generally depends on the joint state and control trajectories of the other agents \cite{Bryson_1975_applied_OCP}.

Prior work on differential games has largely focused on NE computation under convex strategy spaces and objective functions (e.g., \cite{Basar_1987, Ratliff2016, Sadana2023, Salizzoni2025}). However, in many practical systems, agents are subject to shared constraints, where both the objective and strategy set depend on other agents' variables. The feasible set for one agent depends on the actions of the other agents and is no longer independent of them. Problems of this structure are often modeled as a generalized Nash equilibrium problem (GNEP) \cite{Fukushima2011}. 

The GNEP is a fundamental class of noncooperative games with applications in economics, communication, resource allocation, robotics, etc., and was first introduced in \cite{Debreu1952}. The GNEPs are commonly reformulated as finite-dimensional variational inequalities (VIs) \cite{LIANG2017179, Yin2011, Facchinei2010}, or quasi-variational inequalities (QVIs) \cite{Pang_2005, Hazaimah_2025}, and solved using iterative algorithms \cite{Fridovich_2019}.
However, the theoretical guarantees of these reformulation-based approaches are usually established under restrictive assumptions, including convexity of the cost function and feasible sets and monotonicity of the associated variational mapping.

Other solution methods that have been proposed include the relaxation algorithm \cite{vonHeusinger_2009} and the iterative best-response (IBR) method \cite{Sin2020IterativeBR, Miller_2022}. However, both relaxation-based and IBR methods can be computationally demanding because each iteration requires solving a best-response optimization problem for each agent, particularly in nonlinear and constrained game settings.
Moreover, relaxation methods often exhibit slow convergence.
Solving GNEPs is challenging because each agent's feasible strategy set depends on the strategies of other agents through shared constraints, creating strongly coupled optimization problems that are often further complicated by nonconvexity and complementarity structures.

The target$-$attacker$-$defender (TAD) differential game is a representative class of noncooperative differential games. In the classical TAD differential game setting, each agent optimizes its own objective function without cooperating or sharing a joint global objective or constraints, as in previous studies \cite{Shi2024, Li2023, Pachter2014}. However, in practical scenarios, safety and capture constraints depend on the agents' joint states, thereby coupling their feasible strategies. Such interactions naturally lead to a GNEP, in which each agent’s feasible set depends on the strategies of the others. Although \textit{N}-player generalized Nash differential games have been studied analytically in prior works \cite{Barron2023, Hu2025}, the development of efficient numerical methods for solving multi-agent games with shared constraints remains limited.

This gap motivates the present study, which
focuses on the development of a numerical method for solving noncooperative multi-agent generalized Nash differential games (GNDGs) with shared state and control constraints that involve both zero-sum and nonzero-sum structures. 
Motivated by the D-gap penalty reformulation for mathematical programming with complementarity constraints (MPCC) proposed in \cite{Lin_2024_Gap_penalty_CDC}, this study employs a D-gap penalty method to handle complementarity conditions introduced by the shared constraint in the proposed GNDG problem. The D-gap penalty function has a certain "convexity" structure, which enables the use of specialized Hessian regularization methods. The D-gap method's convergence properties were analyzed in \cite{Lin_2025_Gap_penalty_CSL}.

\textbf{Contributions --} 
The main contributions of this study are threefold.
First, we develop a reformulation and numerical solution framework for noncooperative multi-agent GNDG with shared constraints. In the proposed approach, the multi-agent GNDG problem is reformulated as a differential complementarity system. The resulting complementarity conditions are then penalized through a D-gap penalty method, yielding a standard nonlinear programming (NLP) problem formulation. This reformulation enables the use of existing NLP solvers, avoiding the computational intractability in existing multi-agent GNDG solution schemes.

Second, we demonstrate the effectiveness of the proposed method on a TAD differential game problem with shared constraints. 
The proposed TAD differential game setting extends the classical TAD formulation commonly used in the literature \cite{Li2023,Pachter2014}, which generally assumes a simple setting, by combining a zero-sum structure for attacker-target interaction with a nonzero-sum structure for the defender. The defender uses line-of-sight as its payoff function to generate a computationally efficient maneuvering strategy.
The most distinctive setting of the proposed TAD differential game is that the OR-type capture condition is treated as a hard constraint, whereas existing TAD differential game studies typically incorporate these conditions into the objective function \cite{Pachter2014,Shi2024}.

Third, we provide technical guidance on defining suitable initial guesses for the TAD differential game problem. To the best of our knowledge, such guidance has not been explicitly stated in the literature on differential games.
We perform a comparative study of the proposed D-gap penalty method and the IBR method to assess their accuracy, computational efficiency, and practical effectiveness.

The work is organized into the following sections. In Section \ref{sec2}, we provide the multi-agent GNDG problem formulations. Section \ref{sec3} shows how to reformulate the original multi-agent GNDG problem into a differential complementarity system (DCS) and to transform the discretized DCS into a parameterized NLP by using the D-gap penalty method. In Section \ref{sec4}, we demonstrate the proposed reformulation for solving TAD differential games with shared constraints. Section \ref{sec5} presents a numerical study and comparison between the D-gap and IBR methods. Section \ref{sec6} contains concluding remarks and possible future research.

\section{Problem formulation}\label{sec2}

\subsection{Generalized Nash differential game and equilibrium definition}
Consider an $N$-agent nonzero-sum differential game over the time horizon $[0,t_f]$. For each agent $i \in \{1,\ldots,N\}$, we denote $x_i(t) \in \mathbb{R}^{n_i}$ and $u_i(t) \in \mathbb{R}^{m_i}$ the \textit{i}-th agent's state and control variables, respectively. The control is also called "action," "decision," or "strategy." 
Define the joint state and control vectors by
$ x(t) := (x_1(t),\ldots,x_N(t)) \in \mathbb{R}^{n_x} , \;
u(t) := (u_1(t),\ldots,u_N(t)) \in \mathbb{R}^{m_u}$, where $n_x:= \sum_{i=1}^N n_i$, $m_u:= \sum_{i=1}^N m_i$.
When emphasizing the variables of agent $i$, we write
$ x = (x_i,x_{-i}), \; u = (u_i,u_{-i})$,
where $x_{-i}$ and $u_{-i}$ collect the states and controls of all agents other than agent $i$. 
For agent $i$, let $x_i(0)=x_{i,0} \in \mathbb{R}^{n_i}$ be the initial condition, and consider the state dynamics
\begin{equation}
    \dot{x}_i(t)=f_i\bigl(t,x_i(t),u_i(t)\bigr), 
    \qquad x_i(0)=x_{i,0}.
\end{equation}

In the GNDG, each agent optimizes its objective subject to constraints that may depend on the strategies of the other agents. The admissible control set of each agent \textit{i} is denoted by 
$\mathcal{U}_i := \left\{ u_i:[0,t_f]\to\mathbb{R}^{m_i} \; | \;  u_i(t)\in U_i,\ \forall t\in[0,t_f]\right\}$.
Since the GNDG involves shared constraints, the feasible control set of agent \textit{i} depends on the strategies of the other agents \textit{-i} and is defined as follows:
\begin{equation}
    \mathcal{U}_i(u_{-i})=\{u_i \in \mathcal{U}_i \; | \; g(t, x_i(t),x_{-i}(t),u_i(t),u_{-i}(t)) \le 0 \}.
\end{equation}
Here, 
$g:[0,t_f]\times\mathbb{R}^{n_x}\times\mathbb{R}^{m_u}\to\mathbb{R}^{p}$ denotes the shared constraint function.
This coupled strategy set may represent shared constraints such as collision avoidance, resource limitations, or other inter-agent couplings. Given the state $x_{-i}$ and control $u_{-i}$ of the other agents, the agent $i$ solves the following OCP:
\begin{equation}
    \min_{u_i \in \mathcal{U}_i(u_{-i})} J_i(u_i,u_{-i}).
\end{equation}

\begin{definition}
A strategy profile $u^*=(u_1^*,\ldots,u_N^*)$ is called a generalized Nash
equilibrium (GNE) if, for every $i=1,\ldots,N$, $\:$
$u_i^* \in \mathcal{U}_i(u_{-i}^*)$ and
\[
J_i(u_i^*,u_{-i}^*) \le J_i(u_i,u_{-i}^*),
\qquad \forall u_i \in \mathcal{U}_i(u_{-i}^*).
\]
\end{definition}
A GNE is an equilibrium concept for noncooperative differential games in which each agent's feasible control set depends on the other agents' strategies through shared state, control, or terminal constraints.

\subsection{Multi-agent differential game setting}

In this study, we consider an $N$-agent nonzero-sum GNDG over the finite time horizon $[0,t_f]$, with bounded control inputs and shared constraints. 
Each agent has its own objective function and is subject to dynamics, control, shared, and terminal constraints. 
Then, for each agent $i$, the GNDG can be formulated as the following OCP:
\begin{subequations} \label{eq:basic_GNEP}
   \begin{align} 
   & \min_{u_i \in \mathcal{U}_i(u_{-i})} \; J_i(u_i,u_{-i})  \label{eq:GNEP_Ji}\\
    & \text{s.t.} \quad \dot{x}_i(t) =  f_i (\ t, x_i(t), u_i(t) )\, \quad x_i(0) = x_{i,0}, \label{eq:GNEP_fi}  \\   
    & \qquad \; u_i(t) \in U_i, \quad \forall t \in [0,t_f], \label{eq:GNEP_ui} \\
    & \qquad \; g(t, x_i(t),x_{-i}(t),u_i(t),u_{-i}(t)) \le 0, \; \forall t \in [0,t_f],\label{eq:GNEP_g}  \\
    & \qquad \; \psi(\ t_f,x_i(t_f),x_{-i}(t_f))\ = 0.  \label{eq:GNEP_Psi} 
\end{align} 
\end{subequations}
where $\psi:[0,t_f]\times\mathbb{R}^{n_{x}}\to$ $\mathbb{R}^{q}$ denotes the shared terminal constraint function imposed at the final time. 
The terminal constraint \eqref{eq:GNEP_Psi} allows an individual agent to depend, in general, on the terminal states of all agents. 
This setting is relevant for the TAD differential game considered in Section \ref{sec4}, where terminal constraints involve relative configuration among multiple agents.

In this multi-agent GNDG, the shared constraint \eqref{eq:GNEP_g} couples the agents' strategy space, which makes the feasible set of each agent depend on the strategies of the others. It is commonly used to model interactions such as collision avoidance, multiple devices sharing the same power grid, a common carbon-emission limit, etc.
The terminal constraint \eqref{eq:GNEP_Psi} specifies the required final-state condition and
represents practical scenarios in which the agents seek to attain a specific outcome. For example, in a missile guidance game, the interaction ends when the target is intercepted, or in an economic game, when it ensures the inventory level remains nonnegative at the end of the planning horizon.

Since the admissible strategy of agent $i$ must satisfy both the shared constraint \eqref{eq:GNEP_g} and the terminal condition \eqref{eq:GNEP_Psi}, the feasible strategy set is defined as
\begin{equation}
    \mathcal{U}_i(u_{-i}) :=
    \left\{ u_i \in \mathcal{U}_i \;\middle|\;
    \begin{aligned}
        &g\bigl(t, x_i(t), x_{-i}(t), u_i(t), u_{-i}(t)\bigr) \leq 0, \\
        &\psi\bigl(t_f, x_i(t_f), x_{-i}(t_f)\bigr) = 0
    \end{aligned}
    \right\}.
\end{equation}

For each agent $i \in \{1, \ldots, N\}$, the pointwise admissible control set is assumed to be box-constrained and is defined by
\begin{equation}
    U_i := \left\{u_i \in \mathbb{R}^{m_i} \;\middle|\; u_i^{\min}\le u_i \le u_i^{\max}
    \right\}, \label{eq:Ui_box}
\end{equation}
where $u_i^{\min},u_i^{\max}\in\mathbb{R}^{m_i}$ are given bounds satisfying
$u_i^{\min}<u_i^{\max}$ componentwise. 
Equivalently, the box constraint \eqref{eq:GNEP_ui} can be represented pointwise by the finitely many inequality constraints
\begin{equation}
q_i\bigl(u_i(t)\bigr):=
\begin{bmatrix}
u_i(t)-u_i^{\min}\\[2mm]
u_i^{\max}-u_i(t)
\end{bmatrix}
\ge 0, \qquad \forall t\in[0,t_f], \label{eq:Ui_box_q}
\end{equation}
where the inequality is interpreted componentwise.

For systems with linear agent dynamics and convex objective functions, the existence of a pure Nash equilibrium follows under standard theoretical conditions as discussed in \cite{Bressan2010}. 
In the presence of control input, shared and terminal constraints, the problem \eqref{eq:basic_GNEP} is not a standard single-agent OCP but a multi-agent equilibrium problem with coupled feasible sets. This coupling generally yields a nonconvex and nonsmooth structure, which makes direct application of classical optimal control techniques difficult.
Therefore, we reformulate the multiple-agent GNDG into a structure that is more amenable to numerical optimization, which is discussed in the following section.

\section{Solution approach}\label{sec3}

The proposed reformulation method contains four steps: (1) calculating the necessary conditions of the differential game; (2) reformulating the continuous-time multi-agent GNDG as a differential complementarity system; (3) penalizing the complementarity constraints to a new objective function by using the D-gap penalty method, yielding an NLP form; (4) solving the complementarity penalty-based NLP using an off-the-shelf NLP solver.

Throughout this paper, the following assumptions are adopted to facilitate the derivation:
\begin{assumption}
The control input $u_i(t)$ of each agent $i \in \{1,\ldots,N\}$ is bounded, and the dynamics are affine in the control. Specifically, for all $t \in [0,t_f]$, the mapping $f_i\bigl(t,x_i(t),u_i(t)\bigr)$ is affine in $u_i(t)$. \label{ass:assumptions1}    
\end{assumption}

\begin{assumption}
All agents have accurate knowledge of the states of the other agents. \label{ass:assumptions2}
\end{assumption}

\subsection{Reformulate continuous-time OCP into differential complementarity system (DCS) } \label{subsec_3_1}
 In this section, necessary optimality conditions for the GNDG are derived by applying the minimum principle to each agent's OCP. Under suitable regularity assumptions, every sufficiently regular local GNE satisfies the resulting state equations, adjoint equations, Hamiltonian stationarity conditions, and the complementarity conditions associated with the shared constraint.
 These conditions form a coupled continuous-time system that can be interpreted as an infinite-dimensional Karush-Kuhn-Tucker (KKT) condition of the GNDG.

First, we will reformulate the continuous-time OCP in \eqref{eq:basic_GNEP} as a DCS formulation. 
Define the augmented Hamiltonian of the agent $i$ by
\begin{align} \label{eq:Hamiltonian}  
    H_i(t, x_i, x_{-i}, u_i, u_{-i}, \lambda_i, \mu_i) = &  \;L_i(t,x_i, x_{-i},u_i,u_{-i}) +\lambda_i^T f_i(t,x_i,u_i) +\mu_{i}^T g(t,x_i, x_{-i},u_i, u_{-i}).
\end{align}
where $\lambda_i:[0,t_f]\to\mathbb{R}^{n_i}$ denotes the adjoint variable associated with the state dynamics of agent $i$, and $\mu_i:[0,t_f]\to\mathbb{R}^{p}_{+}$ denotes the multiplier associated with the shared path constraint. Then, by applying the minimum principle together with the KKT conditions for the shared constraints, the necessary optimality conditions can be written as follows:
\begin{subequations} \label{eq:min_principle}
    \begin{align}
    & \dot{x_i}(t) = f_i(t, x_i, u_i), \label{eq:state} \\
    & x_i(0) = x_{i,0}, \label{eq:initial_cond} \\
    & \dot{\lambda}_i(t) = - \bigg( \frac{\partial L_i}{\partial x_i} \bigg)^T - \bigg( \frac{\partial f_i}{\partial x_i} \bigg)^T \lambda_i(t) - \bigg( \frac{\partial g}{\partial x_i} \bigg)^T \mu_{i}(t), \label{eq:costate} \\    
    & g(t,x_i, x_{-i},u_i,u_{-i}) \le 0, \\
    & \mu_{i}(t) \ge 0, \\
    & \mu_{i}(t)^Tg(t,x_i,x_{-i},u_i,u_{-i})=0, \\
    & {u}_i^*(t) \in \arg \min_{u_i \in \mathcal{U}_i} H_i(x_i,u_i,\lambda_i, \mu_i),  \label{eq:control} \\
    & \lambda_i(t_f) = \bigg( \frac{\partial \psi}{\partial x_i} (t_f,x_i(t_f),x_{-i}(t_f))\bigg)^T \nu_i, \label{eq:terminal_costate}  
\end{align}
\end{subequations}
where $\nu_i \in \mathbb{R}^{q}$ is the multiplier associated with the terminal equality constraint.

Since the control is bounded within a box constraint \eqref{eq:Ui_box}, with given constants $u_i^{\text{min}}$ and $u_i^{\text{max}}$, and enters the affine dynamics stated in Assumption~\ref{ass:assumptions1}, the Hamiltonian becomes affine with respect to the control. This structure may lead to bang-bang-type optimal controls, where discontinuities arise from the switching function. In our previous work \cite{Isdaryani2025}, this difficulty was handled by replacing the pointwise Hamiltonian minimization over the admissible control set in \eqref{eq:control} with its equivalent element-wise KKT complementarity conditions:
\begin{subequations} \label{eq:CC_all}
    \begin{align}
    s_i(t) - \sigma_i^-(t) +\sigma_i^+(t)=0, \label{eq:CC_0} \\
    0 \leq u_i(t) - u_{i}^{\min} \perp \sigma_i^-(t) \geq 0, \label{eq:CC_1}\\
     0 \leq u_{i}^{\max} - u_i(t) \perp \sigma_i^+(t) \geq 0, \label{eq:CC_2}
    \end{align}
\end{subequations}
where $\sigma_i(t)=(\sigma_i^-, \sigma_i^+) \in \mathbb{R}^{2m_i}$ is the vector of Lagrangian multipliers corresponding to \eqref{eq:Ui_box_q},
$s_i(t):= \Big(\frac{\partial L_i}{\partial u_i} \Big)^T + \Big(  \frac{\partial f_i}{\partial u_i} \Big)^T \lambda_i(t) 
+  \Big( \frac{\partial g}{\partial u_i} \Big)^T \mu_{i,-i}(t) \in \mathbb{R}^{m_i}$ is the switching function given by the gradient of the Hamiltonian with respect to the control input, and $\alpha \perp \beta$ means two vectors $\alpha$ and $\beta$ satisfy $\alpha^T \beta=0$.

For the problem with inequality constraint \eqref{eq:GNEP_g}, the minimum principle yields an augmented Hamiltonian \eqref{eq:Hamiltonian} with a nonnegative Lagrange multiplier \(\mu_i(t)\in\mathbb{R}^{p}_{+}\). The corresponding first-order feasibility of admissible variations and local optimality implies the pointwise complementarity condition
\begin{equation}
    0 \leq \mu_i(t) \perp -g(t,x_i,x_{-i},u_i, u_{-i}) \geq 0, \label{eq:CC_3}
\end{equation}
almost everywhere, implying that inactive constraints do not affect the optimal solution.
This complementarity derives from the first-order feasibility of admissible variations and standard minimum principle conditions for path inequalities. The derivation follows the standard first-variation argument in the calculus of variations (see \cite{Filip_2018}, Ch. 3) and the details are provided in Appendix \ref{app1}.

The bounded control constraints are then enforced via the complementarity slackness conditions \eqref{eq:CC_all}. 
Putting all conditions \eqref{eq:min_principle}, \eqref{eq:CC_all}, and \eqref{eq:CC_3} together, we obtain the DCS formulation that represents the original multi-agent differential game problem in \eqref{eq:basic_GNEP}. For numerical implementation, we consider the discretized DCS formulation, obtained by using the explicit Euler method, as follows:
\begin{subequations} \label{eq:DCS}
    \begin{align}
         & {x}_{i, k+1} = x_{i,k} + f_i(t_k, x_{i,k}, u_{i,k}) \Delta t, \: k=0,...,K-1, \label{DCS:x_dot} \\
         & x_{i,0} = x_{i,0}, \label{DCS:x_0} \\
         & \lambda_{i,k+1} = \lambda_{i,k} - \Delta t 
         \bigg[ \Big( \frac{\partial L_i}{\partial x_i} (t_k, x_{i,k}, u_{i,k}) \Big)^T + \Big(\frac{\partial f_i}{\partial x_i}(t_k, x_{i,k}, u_{i,k}) \Big)^T \lambda_{i,k}   \nonumber \label{DCS:costate} \\ 
         & \qquad \quad + \Big(\frac{\partial g}{\partial x_i}(t_k, x_{i,k}, x_{-i,k}, u_{i,k}, u_{-i,k} ) \Big)^T \mu_{i,k} \bigg], \\
         & \lambda_{i,K} = \Big( \frac{\partial \psi}{\partial x_i} (t_K,x_{i,K}) \Big)^T \nu_{i}, \\
         & 0 \leq u_{i,k} - u_{i}^{\min} \perp \sigma_{i,k}^- \geq 0, \label{DCS:cons_u_min} \\
         & 0 \leq u_{i}^{\max} - u_{i,k} \perp \sigma_{i,k}^- - s_{i,k} \geq 0, \label{DCS:cons_u_max} \\
         & 0 \leq \mu_{i,k} \perp -g(x_{i,k},x_{-i,k},u_{i,k}, u_{-i,k}) \geq 0, \label{DCS:cons_g} \\
         & \psi{(t_K,x_{i,K},x_{-i,K})} = 0,
    \end{align}
\end{subequations}
where $\Delta t := t_f / K$ is the time step and $K$ denotes the number of stages. For this reformulation, using \eqref{eq:CC_0}, $\sigma_i^{+}$ is eliminated from \eqref{eq:CC_2} and results in the complementarity constraint in \eqref{DCS:cons_u_max}. 

\subsection{D-gap penalty method for reformulating DCS into NLP form }

The DCS in \eqref{eq:DCS} has three types of complementarity conditions, resulting in a nonconvex feasible set and a nonsmooth problem. To overcome these issues, we reformulate the DCS into a parameterized NLP form by employing the D-gap penalty method. 
The D-gap penalty method is used to penalize the complementarity constraints in the objective function. It replaces the explicit complementarity conditions (\ref{DCS:cons_u_min})--(\ref{DCS:cons_g}) with a gap-function-based penalty term, yielding a standard NLP formulation. The following is the definition of the D-gap function proposed in \cite{Lin_2025_Gap_penalty_CSL}.
\begin{definition} 
    Let $\xi$, $\eta \in \mathbb{R}^{n_\xi}$ be two variables, $a$, $b$ be two given constants satisfying $b>a>0$, and $\varphi^{ab}: \mathbb{R}^{n_\xi} \times \mathbb{R}^{n_\xi} \to \mathbb{R}$ be a function given by
    \begin{equation} \label{eq:DGap}
        \varphi^{ab}(\xi, \eta) = \varphi^a(\xi, \eta) - \varphi^b(\xi, \eta),
    \end{equation}
    where $\varphi^a$, $\varphi^b : \mathbb{R}^{n_\xi} \times \mathbb{R}^{n_\xi} \to \mathbb{R}$ are the functions defined by
    \begin{align} \label{eq:DGap_2}
    & \varphi^{a}(\xi, \eta) = \frac{1}{2a} \left( \| \eta \|_2^2 - \| \text{max}(0, \eta - a \xi) \|_2^2 \right), \nonumber \\
    & \varphi^{b}(\xi, \eta) = \frac{1}{2b} \left( \|\eta \|_2^2 - \| \text{max}(0, \eta - b \xi)\|_2^2 \right).
    \end{align}
   We call $\varphi^{ab}$ the D-gap function, where D stands for Difference.
\end{definition}
The fundamental properties of the D-gap function are summarized below  \cite{Facchinei_VI_and_CC_2003}:

\begin{proposition} \label{props_1}
Let \(0<a<b\), and let \(\varphi^{ab}:\mathbb{R}^{n_\xi}\times
\mathbb{R}^{n_\xi}\to\mathbb{R}\) be the D-gap function. Then the following
properties hold:
\begin{enumerate}
    \item \textit{Differentiability:} \(\varphi^{ab}\) is Lipschitz-continuously differentiable.
    
    \item \textit{Nonnegativity:} $\;$ $\varphi^{ab}(\xi,\eta)\ge 0,
    \quad \forall \xi,\eta\in\mathbb{R}^{n_\xi}$.
    
    \item \textit{Equivalence:}  $\varphi^{ab}(\xi,\eta)=0
    \quad \text{if and only if} \quad
    0\le \xi \perp \eta \ge 0$.
\end{enumerate}
\end{proposition}

By Proposition \ref{props_1}, the D-gap function satisfies equivalence and nonnegativity properties. Consequently, the complementarity constraints arising in the multi-agent GNDGs \eqref{DCS:cons_u_min}--\eqref{DCS:cons_g} can be penalized via the D-gap function \eqref{eq:DGap}, yielding the reformulated expression as follows:
\begin{subequations} \label{eq:Dgap_all_const}
    \begin{align}    
        & \varphi^{ab}(u_{i,k} - u_{i,k}^{\text{min}}, \sigma_{i,k}^-), \label{eq:Dgap_u_min} \\
        & \varphi^{ab}(u_{i,k}^{\text{max}} - u_{i,k}, \sigma_{i,k}^- - s_{i,k}), \label{eq:Dgap_u_max} \\
        & \varphi^{ab}(\mu_{i,k}, -g(x_{i,k}, x_{-i,k}, u_{i,k}, u_{-i,k})). \label{eq:Dgap_g}
    \end{align}
\end{subequations}   

The DCS problem \eqref{eq:DCS} can be reformulated into the parameterized NLP by replacing the complementarity conditions \eqref{DCS:cons_u_min}--\eqref{DCS:cons_g} with corresponding D-gap functions \eqref{eq:Dgap_u_min}--\eqref{eq:Dgap_g}, respectively, and then
adding these functions as penalty terms to the objective function. The parameterized NLP formulation with the D-gap penalty method is written as follows:
\begin{subequations} \label{eq:Dgap}
    \begin{align}
        & \min_{u_i, \sigma_i, \mu_i, \nu} \; \sum_{i \in \{T,A,D\}} \rho_i \sum_{k=0}^K w_k \Big\{ \varphi^{ab}(u_{i,k} - u_{i,k}^{\text{min}}, \sigma_{i,k}^-) 
         + \varphi^{ab}(u_{i,k}^{\text{max}} - u_{i,k}, \sigma_{i,k}^- - s_{i,k}) \nonumber \\
        & \qquad \qquad + \varphi^{ab}(\mu_{i,k}, -g(x_{i,k}, x_{-i,k}, u_{i,k}, u_{-i,k})) \Big\} \label{eq:Dgap_J} \\
        & \text{s.t.} \: \: {x}_{i, k+1} = x_{i,k} + f_i(t_k, x_{i,k}, u_{i,k}) \Delta t, \: k=0,...,K-1, \\
        & \quad x_{i,0} = x_{i,0}, \\
        & \quad \lambda_{i,k+1} = \lambda_{i,k} - \Delta t 
         \bigg[ \Big( \frac{\partial L_i}{\partial x_i} (t_k, x_{i,k}, u_{i,k}) \Big)^T 
         + \Big(\frac{\partial f_i}{\partial x_i}(t_k, x_{i,k}, u_{i,k}) \Big)^T \lambda_{i,k}
         + \Big(\frac{\partial g}{\partial x_i}(t_k, x_i, x_{-i}, u_i, u_{-i} ) \Big)^T \mu_{i,k} \bigg], \\
        & \quad \lambda_{i,K} = \bigg( \frac{\partial \psi}{\partial x_i} (t_K,x_{i,K},x_{-i,K}) \bigg)^T \nu_i, \\
        & \quad \psi(t_K,x_{i,K}, x_{-i,K}) = 0,
    \end{align}
\end{subequations}
where $w_k = w_0,...,w_K$ are trapezoidal weights that are defined as $w_0 = w_K = \Delta{t}/2$ and $w_1=w_2=\cdots=w_{K-1}=\Delta{t}$, with $k=1,...,K$, and $\rho_i$ being the penalty parameter with $\rho_i>0$. 
The influence of different parameter combinations, $a$ and $b$, on the D-gap contour and feasible region can be observed in \cite{Lin_2024_Gap_penalty_CDC}, and the convergence properties were analyzed in \cite{Lin_2025_Gap_penalty_CSL}.

Now, the multi-agent game's objective function \eqref{eq:Dgap_J} is reformulated as a residual-minimization formulation of the first-order necessary conditions of the GNDG. 
Therefore, its solution should be interpreted as an approximate stationary solution satisfying the discretized necessary conditions while enforcing the complementarity residual toward zero through the D-gap penalty terms.
By embedding the complementarity condition in the cost function, the proposed reformulation \eqref{eq:Dgap} allows one to use an existing NLP solver.
In the following discussion, we focus on solving the TAD differential game by using the proposed D-gap penalty method to illustrate an application of the GNE problem framework in game theory.

\section{Target-Attacker-Defender differential game formulation} \label{sec4}

\subsection{Model of TAD differential game}
 In the TAD differential game, the attacker aims to capture the moving target, while the target attempts to evade the attacker. The defender seeks to intercept the attacker while ensuring the safety of the target; such behavior commonly occurs in nature, for example, when adult animals place themselves between vulnerable young and an approaching predator.
Mathematically, this setting introduces nonconvex interactions through the distance-based capture or interception conditions among agents, further motivating the need for a suitable reformulation.

The agents in the game are represented by $i \in \{T, A, D\}$, which includes the target (\textit{T}), attacker (\textit{A}), and the defender (\textit{D}). Let $x_i(t)=[p_{x,i}(t), p_{y,i}(t),\phi_i(t)]^T$ $\in$ $\mathbb{R}^{3}$ and $u_i(t)$ $\in$ $\mathbb{R}$ denote the state vector and control input, respectively, for agent \textit{i}. The speeds of agents are denoted by a constant $V_i$. Thus, the dynamics of the agents are defined by:
\begin{equation} \label{eq:TAD_dynamics}
    \dot{x}_i = f_i (x_i, u_i) = 
    \begin{bmatrix}
        V_i \cos \phi_i \\ V_i \sin \phi_i \\ u_i
    \end{bmatrix}.
    \end{equation}
Relative vectors and Euclidean distances (2D positions) are written as:
\begin{subequations}
\begin{align}
    & r_{AT} = \begin{bmatrix}
        p_{x,A} - p_{x,T} \\ p_{y,A} - p_{y,T}
    \end{bmatrix}, \quad 
    P_{AT} = \| r_{AT} \|, \label{eq:P_at} \\
    & r_{AD} = \begin{bmatrix}
        p_{x,A} - p_{x,D} \\ p_{y,A} - p_{y,D}
    \end{bmatrix}, \quad 
    P_{AD} = \| r_{AD} \|, \label{eq:P_ad} \\
    & r_{DT} = \begin{bmatrix}
        p_{x,D} - p_{x,T} \\ p_{y,D} - p_{y,T}
    \end{bmatrix}, \quad 
    P_{DT} = \| r_{DT} \|. \label{eq:P_dt}
\end{align}    
\end{subequations}

\begin{figure}[b]
\centering
\includegraphics[width=0.35\textwidth]{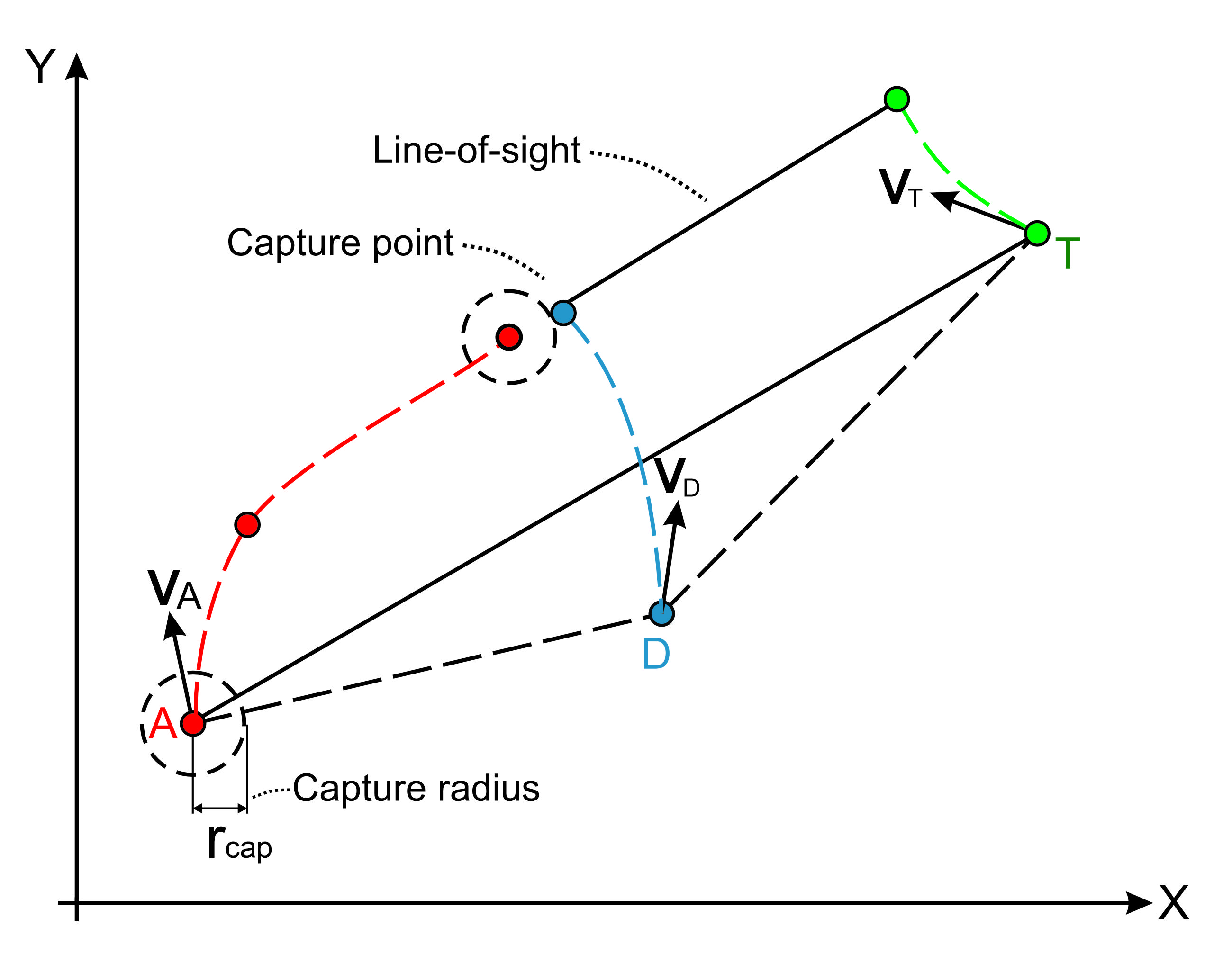} 
\caption{Geometric illustration of the LOS configuration in the TAD differential game. The LOS is defined as the straight line connecting the attacker (A) and the target (T). The velocity vectors $V_T$, $V_A$, and $V_D$ denote the instantaneous directions of motion of the target, attacker, and defender, respectively. The LOS changes continuously over time. The defender (D) moves to the active LOS and remains there until capturing the attacker.}
\label{fig:LOS}
\end{figure}
    
The game scenario is that the attacker aims to capture the target as soon as possible by minimizing the squared distance, while the target wants to evade the attacker by maximizing it. 
The objective functions for the attacker and target are given by:
\begin{align}
    & J_A (x_A, x_T) = \int_0^{t_f} P_{AT}^2 dt \label{eq:JA} \\
    & J_T (x_T, x_A) = - \int_0^{t_f} P_{AT}^2 dt. \label{eq:JT}
\end{align}
These objective functions exhibit a zero-sum game structure, where one agent's gain is exactly equal to the other's loss.

In defensive strategies, the primary objective of the defending agent is to maintain a spatial configuration that obstructs the direct trajectory between the attacking agent and the protected target. This defensive mechanism can be formulated mathematically through a line-of-sight (LOS) constraint \cite{Kumar_2021,Jianqing2024}, as shown in Figure \ref{fig:LOS}, which quantifies the defender's positioning relative to the linear path connecting the attacker and the target. 

Geometrically, the defender lies on the LOS between the attacker and the target when $P_{AD}(t) + P_{DT}(t) = P_{AT}(t)$. To bring this geometric idea into an OCP, we introduce the LOS error: 
\begin{equation}
    Z(t) = P_{AD}(t) + P_{DT}(t) -P_{AT}(t).
\end{equation}
This LOS error is defined as the defender's objective function as follows:
\begin{equation} \label{eq:JD}
    J_D(x_D, x_A, x_T) = \int_0^{t_f} Z^2(t) dt.
\end{equation}

The constraints of the proposed TAD differential game problem include dynamics, control inputs, collision avoidance, and terminal constraints. While the strategy set for each agent is bounded within a box-constrained input, 
\begin{equation}
    u_i^{\mathrm{min}} \leq u_i(t)\leq u_i^{\mathrm{max}}, i\in \{T,A,D\}. \label{eq:TAD_box_cons}
\end{equation}
Collision avoidance as a shared constraint is applied only to the defender and target $(g_{DT})$ to prevent collisions between these two agents,
\begin{equation} \label{eq:TAD_shared_cons}
    g_{DT}(x_D(t), x_T(t)) = r_{\text{col}} - \|r_{DT}\| \leq 0, \forall t \in [0,t_f],
\end{equation}
where $r_{col}$ is the minimum clearance distance to avoid collisions. 

Let the attacker-target capture function and defender-attacker interception function be defined as $g_{AT}(t) = P_{AT}(t) - r_{\mathrm{cap}},$ and $g_{AD}(t) = P_{AD}(t) - r_{\mathrm{int}}$, 
where \(r_{\mathrm{cap}}\) and \(r_{\mathrm{int}}\) denote the capture and interception radii, respectively. 
The game terminates at the first time the trajectory enters either capture set,
\begin{equation}
    t_f=\text{inf} \{ t\ge 0: g_{AT}(t) \leq 0 \: \lor \; g_{AD}(t)\leq 0 \}.
\end{equation}
Assuming the initial state satisfies \(g_{AT}(0)>0, \; g_{AD}(0)>0\), and the trajectories are continuous, the first capture event occurs on the boundary of one capture set. Hence, terminal constraints of the proposed TAD differential game can be compactly written as follows:
\begin{equation} \label{eq:TAD_terminal_cons}
    \psi(t_f, x_i(t_f), x_{-i}(t_f)) = g_{AT}(t_f)g_{AD}(t_f)=0.
\end{equation}

Suppose that the shared path constraint \eqref{eq:TAD_shared_cons} applies only to the defender-target and the terminal constraint \eqref{eq:TAD_terminal_cons} applies to all agents. Consequently, the feasible strategy sets of the target and defender depend on each other's strategies through the shared constraint, while the attacker’s feasible strategy set remains independent of the other agents’ strategies with respect to this constraint. For the proposed TAD differential game, the strategy sets of all agents are defined as follows:
\begin{equation}\label{eq:Ui_TAD}
\mathcal U_i(u_{-i})=
\begin{cases}
\{u_T(\cdot)\in\mathcal U_T \mid g_{DT}\le 0,\ \psi=0\},\ i=T, \\
\{u_D(\cdot)\in\mathcal U_D \mid g_{DT}\le 0,\ \psi=0\},\ i=D, \\
\{u_A(\cdot)\in\mathcal U_A \mid \psi=0\},\ i=A,
\end{cases}
\end{equation}
where the constraint $g_{DT}\le 0$ is enforced pointwise in time, as written in \eqref{eq:TAD_shared_cons}. In contrast, $\psi=0$ specifies a shared terminal condition, which is required to hold at $t=t_f$.

In the classical TAD differential game setting, the terminal constraints \eqref{eq:TAD_terminal_cons} are usually defined geometrically and assume the fixed target's terminal positions. In this study,  \eqref{eq:TAD_terminal_cons} has a moving terminal target set whose locations depend explicitly on the terminal states of the opposing agents, while the shared constraint \eqref{eq:TAD_shared_cons} couples the admissible trajectories throughout the planning horizon. As a result, the feasible trajectory set for each agent depends on other agents' unknown trajectories, reflecting the competitive nature of this game. Both the terminal capture condition \eqref{eq:TAD_terminal_cons} and the collision avoidance constraint \eqref{eq:TAD_shared_cons} induce strategy-dependent feasible sets, therefore classifying this TAD differential game as a GNDG problem.  
Combining equations \eqref{eq:JA}, \eqref{eq:JT}, \eqref{eq:JD}, \eqref{eq:TAD_box_cons}, \eqref{eq:TAD_shared_cons}, and \eqref{eq:TAD_terminal_cons} yields the compact form of the OCP, as written in \eqref{eq:basic_GNEP}, for each agent.

\subsection{Solution of TAD differential game}
We will employ the minimum principle to define the necessary optimality conditions \eqref{eq:min_principle} for the proposed TAD differential game. Let $\lambda_i(t)=[\lambda_{i,x}, \lambda_{i,y}, \lambda_{i,\phi}]^T, i \in \{T,A,D\}$. Then, the Hamiltonian of the proposed TAD differential game is defined as 
\begin{subequations}
    \begin{align}
        & H_A = P_{AT}^2 + \lambda_A^Tf_A(x_A,u_A,t), \\
        & H_T = -P_{AT}^2 + \lambda_T^T f_T(x_T,u_T,t) + \mu_{DT|T} g_{DT}(x_T, x_D), \\
        & H_D = Z^2 + \lambda_D^T f_D(x_D,u_D,t) + \mu_{DT|D} g_{DT}(x_D, x_T),
    \end{align}
\end{subequations}
where \(\mu_{DT|T}\) and \(\mu_{DT|D}\) are the path-constraint multipliers for the shared constraint that appear in the target's and defender’s Hamiltonian, respectively.
Let $\lambda_{i,xy} = [\lambda_{i,x},\lambda_{i,y}]^T$. Then, the costate equations are given by
\begin{subequations} \label{eq:TAD_costate_all}
    \begin{align}
        & \dot{\lambda}_{i,\phi} = \lambda_{i,x} V_i \sin \phi_i - \lambda_{i,y} V_i \cos \phi_i, \: i \in \{ T,A,D\}, \label{eq:TAD_costate_phi}\\
        & \dot{\lambda}_{A,xy} = -2r_{AT}, \label{eq:TAD_costate_A} \\
        & \dot{\lambda}_{T,xy} = -2r_{AT} - \mu_{DT|T} \nabla_{x_T}g_{DT}, \label{eq:TAD_costate_T} \\
        & \dot{\lambda}_{D,xy} = - \left( 2Z \nabla_{x_D}Z + \mu_{DT|D} \nabla_{x_D} g_{DT} \right).
    \end{align}
\end{subequations}

By using \eqref{eq:terminal_costate}, the terminal conditions for each agent are given by:
\begin{subequations} \label{eq:TAD_terminal_costate}
    \begin{align}
        & \lambda_{i,\phi}(t_f) = 0, \: \forall i \in \{T,A,D\}, \\
        & \lambda_{A,xy} (t_f) = \nu_A\left( g_{AD}(t_f) \frac{r_{AT}(t_f)}{P_{AT}(t_f)} + g_{AT}(t_f) \frac{r_{AD}(t_f)}{P_{AD}(t_f)} \right) , \\
        & \lambda_{T,xy} (t_f) = \nu_T \left( g_{AD}(t_f) \left( -\frac{r_{AT}(t_f)}{P_{AT}(t_f)} \right) \right) , \\
        & \lambda_{D,xy} (t_f) = \nu_D \left( g_{AT}(t_f) \left( -\frac{r_{AD}(t_f)}{P_{AD}(t_f)} \right) \right),
    \end{align}
\end{subequations}
where $\nu_A, \nu_T, \nu_D \in \mathbb{R}$ are the terminal Lagrange multipliers of the attacker, target, and defender, respectively.

As discussed in Subsection \ref{subsec_3_1}, the bounded control inputs \eqref{eq:TAD_box_cons} and the shared constraint \eqref{eq:TAD_shared_cons} can be reformulated into the following complementarity conditions.
\begin{subequations} \label{eq:TAD_CC}
    \begin{align}
        & 0 \leq u_i(t) - u_i^{\min} \perp \sigma_i^-(t) \geq 0, \: i \in \{T,A,D\} \\
        & 0 \leq u_i^{\max} - u_i(t) \perp \sigma_i^-(t) - s_{i}(t) \geq 0, \\
        & 0 \leq \mu_{DT}(t) \perp - g_{DT}(x_D(t),x_T(t)) \geq 0,
    \end{align}
\end{subequations}
where \(\sigma_i^-(t)\) is the nonnegative Lagrange multiplier associated with the lower-bound constraint of the control input $u_i(t)$, $s_i(t):= \Big(\frac{\partial L_i}{\partial u_i} \Big)^T + \Big(  \frac{\partial f_i}{\partial u_i} \Big)^T \lambda_i(t) +  \Big( \frac{\partial g}{\partial u_i} \Big)^T \mu_{i,-i}(t), \: i \in \{ T,D\}$ and $s_A(t):= \Big(\frac{\partial L_A}{\partial u_A} \Big)^T + \Big(  \frac{\partial f_A}{\partial u_A} \Big)^T \lambda_A(t)$. In the proposed TAD scenario, the attacker does not consider the collision-avoidance constraint.

The proposed TAD differential game problem formulation can be expressed as a discretized DCS as written in \eqref{eq:DCS}. Next, the complementarity conditions in \eqref{eq:TAD_CC} are penalized into the objective function by using the D-gap penalty method \eqref{eq:DGap}. For $k=0,1,...,K$, the penalty-based NLP with D-gap method for the TAD differential game is written as follows:
\begin{align}
         \min_{u_i, \sigma_i, \mu_{DT}, \nu} \;  \sum_{i \in \{T,A,D\}} & \rho_{u,i} \sum_{k=0}^K w_k \Big\{ \varphi^{ab}(u_{i,k} - u_{i,k}^{\text{min}}, \sigma_{i,k}^-)  
        + \varphi^{ab}(u_{i,k}^{\text{max}} - u_{i,k}, \sigma_{i,k}^- - s_{i,k}) \Big\} \nonumber \\
        & + \rho_{g} \sum_{k=0}^K w_k \Big\{ \varphi^{ab}(\mu_{DT,k}, -g_{DT}(x_{D,k},x_{T,k},u_{D,k}, u_{T,k})) \Big\} ,      
\end{align}
subject to state equations \eqref{eq:TAD_dynamics}, costate equations \eqref{eq:TAD_costate_all}, terminal costate conditions \eqref{eq:TAD_terminal_costate}, and capture conditions \eqref{eq:TAD_terminal_cons}. 

The proposed NLP is constructed from the first-order necessary conditions of the GNDG, derived using the minimum principle together with the KKT conditions associated with the shared constraints. These conditions include the state dynamics, costate equations, stationarity conditions, and complementarity conditions. The resulting continuous-time optimality system is then discretized and reformulated as a residual-minimization NLP. Since the NLP is nonlinear and nonconvex, the iterative solver is generally sensitive to the initial guess and may converge to different local stationary solutions. Therefore, an appropriate initialization is required to provide a physically meaningful seed trajectory and control history, from which the solver refines the solution toward a stationary point satisfying the discretized necessary conditions.

The initial guess is constructed using a geometry-informed rule consistent with the TAD interaction.
The prescribed initial data are the Cartesian positions \(\mathbf{p}_{i,0}=[x_{i,0},y_{i,0}]^T\).
When the initial heading is not prescribed, \(\phi_{i,0}\) is assigned according to the agent's tactical role: the attacker is oriented toward the target, the defender toward the attacker, and the target away from the attacker with a bias toward the defender.

For the attacker, the reference vector is $ \mathbf{r}_{AT,0}=\mathbf{p}_{T,0}-\mathbf{p}_{A,0}$.
Thus, its initial heading is taken as the angle of this vector measured counterclockwise from the positive \(x\)-axis:
$ \phi_{A,0} = \operatorname{atan2} \bigl(y_{T,0}-y_{A,0},x_{T,0}-x_{A,0}\bigr)$ \footref{fn:1}.
For the defender, the reference vector is defined as $\mathbf{r}_{DA,0}=\textbf{p}_{A,0}-\textbf{p}_{D,0}$, and the initial heading of the defender is given by $\phi_{D,0} = \text{atan2}(y_{A,0}-y_{D,0},x_{A,0}-x_{D,0})$ 
\footnote{The two-argument arctangent function, denoted by \(\operatorname{atan2}(y,x)\) is defined as the unique angle
\(\theta\in(-\pi,\pi]\) satisfying
\(
\cos\theta=\frac{x}{\sqrt{x^2+y^2}},
\qquad
\sin\theta=\frac{y}{\sqrt{x^2+y^2}},
\)
for \((x,y)\neq(0,0)\) \cite{Ukil_2011}. If an angle in \([0,2\pi)\) is required, negative values can be mapped to \(\theta+2\pi\). \label{fn:1}}.

In contrast, the target exhibits multiple tactical tendencies. Its initial motion is intended to reflect both a survival response away from the attacker and a protective inclination toward the defender. Therefore, two relative vectors are introduced,
\begin{equation} \label{eq:relative_vector}
    \mathbf{r}_{TA,0}= \textbf{p}_{T,0} - \textbf{p}_{A,0}, \quad 
    \mathbf{r}_{DT,0} = \textbf{p}_{D,0} - \textbf{p}_{T,0}, 
\end{equation}
where $\mathbf{r}_{TA,0}$ represents the main response of the target to moving away from the attacker, and $\mathbf{r}_{DT,0}$ represents the cooperative protection tendency. 
The target initial heading is then built as a weighted combination of the normalized direction away from the attacker and a weaker bias toward the defender,
\begin{equation}
    \textbf{d}_{T,0}= \frac{\mathbf{r}_{TA,0}} {||\mathbf{r}_{TA,0}||} + \alpha \frac{ \mathbf{r}_{DT,0}} {||{\mathbf{r}_{DT,0}}||},  \:\ \alpha \geq 0,
\end{equation}
where $\alpha$ is a nonnegative weighting parameter that controls the influence of the defender-oriented component.
We define $\textbf{d}_{T,0} = [d_{T,0}^{(1)}, d_{T,0}^{(2)}]^T$, where $d_{T,0}^{(1)}$ and $d_{T,0}^{(2)}$ denote the \textit{x}-component and \textit{y}-component of $\textbf{d}_{T,0}$, respectively.
Thus, the initial heading angle of the target is defined by
\begin{equation}
    \phi_{T,0} = \text{atan2}(\textbf{d}_{T,0}^{(2)}, \textbf{d}_{T,0}^{(1)}).
\end{equation}
The parameter $\alpha$ is introduced only for constructing the target's initial guess and does not modify the original game formulation.
Since the target's primary behavior is to escape the attacker, we use a small positive value, \(\alpha=0.4\), to ensure that the attacker-avoidance component remains dominant.

\section{Numerical studies}\label{sec5}

The proposed D-gap penalty method to solve the TAD generalized Nash differential game is implemented in MATLAB R2025b using the CasADi symbolic framework \cite{Andersson2018}. All simulations were performed on a laptop with a 13th-generation Intel Core i7 2.5GHz processor. The IPOPT solver \cite{Wachter_2006} is employed with a maximum of 1000 iterations and a convergence tolerance of $10^{-6}$. 

The proposed method is implemented using a continuation method with the same initial guess and a progressively increasing penalty parameter $\rho$.
We set the value of penalty parameters $\rho_{u,i}=\rho_g = \rho$ and increase the penalty parameter by $\rho^{j+1}=\min(2\rho^j, \rho^*)$ from $\rho^0=10$ to $\rho^*=10^4$. 
For all TAD differential game scenarios, the D-gap penalty parameters are fixed at $b=1/a=10$, following the parameter-tuning analysis reported in \cite{Isdaryani2025}, which analyzed solver convergence and complementarity violations across two-player differential games.

\subsection{Comparison against the Iterative Best Response method}
We compare the proposed method with the IBR method to evaluate the effectiveness of the optimal strategy obtained for solving the GNDG. This comparison examines the differences between the D-gap and IBR methods with respect to their mathematical structure and numerical techniques.

The IBR is a fixed-point algorithm that computes a Nash equilibrium by iteratively solving each agent's optimization problem while keeping others' strategies fixed.
In the proposed multi-agent GNDG, this procedure provides a decentralized approximation of the equilibrium because each agent updates only its own state and control trajectory based on the latest available trajectories of the other agents.

Given the other agents' state and control variables $\{ x_{-i}^k,u_{-i}^k \}$ at iteration $k$, the best-response of agent $i$ is obtained by solving the following OCP:
\begin{subequations}\label{eq:IBR}
\begin{align}
    \min_{x_i,u_i,l_i} \quad 
    & J_i(u_i,u_{-i}^k) + \rho_i l_i, \label{eq:IBR_J} \\
    \text{s.t.}\quad
    & \dot{x}_i(t)=f_i(t,x_i(t),u_i(t)), \quad \forall t \in[0,t_f], \label{eq:IBR_dotx}\\
    & x_i(0)=x_{i,0}, \label{eq:IBR_x0}\\
    & u_i(t)\in [u_i^{\min},u_i^{\max}], \forall t\in[0,t_f], \label{eq:IBR_u}\\
    & g\bigl(t,x_i(t),x_{-i}^k(t),u_i(t),u_{-i}^k(t)\bigr)\le 0, \; \forall t\in[0,t_f], \label{eq:IBR_g}\\
    & \psi\bigl(t_f,x_i(t_f),x_{-i}^k(t_f)\bigr)\le l_i, \quad l_i\ge 0. \label{eq:IBR_psi}
\end{align}
\end{subequations}

Here, $x_{-i}^k$ and $u_{-i}^k$ denote the fixed trajectories and controls of the other two players at iteration $k$. For example, when $(i=A)$, then $(-i={D,T})$; when $(i=D)$, then $(-i={A,T})$; and when $(i=T)$, then $(-i={A,D})$.
The objective functions $J_i$ are written in \eqref{eq:JA},\eqref{eq:JT}, and \eqref{eq:JD}, $\psi_i(t_f,x_i(t_f),x_{-i}(t_f))$ denotes the terminal constraint function \eqref{eq:TAD_terminal_cons}, $l_i$ is a nonnegative slack variable introduced to relax the terminal constraint, and $\rho_i>0$ is associated penalty parameter.

In this numerical study, the attacker first solves its OCP by assuming that the target's and defender's trajectories are given, thereby defining the attacker's best-response mapping as \(u_A^ {k+1}=BR_A(u_T^k,u_D^k)\). The target then updates its strategy by using the newly computed attacker trajectory and the previous defender trajectory, giving \(u_T^{k+1}=BR_T(u_A^{k+1},u_D^k)\).
Finally, the defender computes its best response using the updated trajectories of both the attacker and the target, resulting in \(u_D^{k+1} = BR_D(u_A^{k+1},u_T^{k+1})\). This sequential solution of the three OCPs constitutes one IBR iteration.
The process is repeated until convergence to a best-response fixed point.
If the iteration converges, that is, if $u^{k+1}\approx u^k$, then the limit point $u^*$ satisfies the fixed-point condition
\begin{equation}
    u_i^*=BR_i(u_{-i}^*), \qquad i\in\{T,A,D\}.
\end{equation}

For the present comparison, an important distinction is that the D-gap penalty method can accommodate the first-capture terminal logic as a hard switching constraint as expressed in \eqref{eq:TAD_terminal_cons}. In this context, the first-capture logic means that the terminal outcome is selected according to the capture event that occurs first, whether the defender intercepts the attacker before the attacker captures the target or the attacker reaches the target first.
By contrast, in the IBR formulation, the slack-penalized terminal constraint is introduced to avoid enforcing the terminal constraint as a hard constraint at every intermediate best-response step, as in \eqref{eq:IBR}. Since each player optimizes while the other two players’ trajectories are fixed at their current iterates, the resulting terminal geometry may not yet be compatible with the exact capture condition. A hard terminal constraint may therefore make the individual best-response OCP infeasible or numerically unstable. The slack variable $l_i$ provides a controlled measure of terminal violation, while the penalty term $\rho_i l_i$ discourages such violations.

\subsection{Simulation results}
The simulation was conducted with the number of discretization stages $K=100$.
The capture, intercept, and collision-safety radii were set to $r_{\text{cap}} = r_{\text{int}} =  r_{\text{col}} =  0.3$. The attacker and defender speeds were set to \(V_A=V_D=1\). The speed ratio is defined as \(\gamma=V_T/V_A\), with \(\gamma<1\). In this simulation, \(\gamma\) was set to $0.7$.
In general, we assume that the attacker is faster than the target. 

To evaluate the computation time and trajectory performance of the proposed methods, the TAD differential game was simulated under six initial configurations (cases 1–6), with the corresponding settings summarized in Table \ref{tab:initial_simulation_setting}.
For clarity and conciseness, trajectory and control-input plots are presented only for two representative cases that illustrate the key system behaviors. The results for all remaining cases are summarized in Tables \ref{tab:compare_comput_time} and \ref{tab:compare_accuracy}.

The terminal time $t_f$ was selected separately for each case according to the corresponding initial engagement geometry. Since different initial configurations may require different durations for capture or interception conditions to be reached, the values of $t_f$ listed in Table \ref{tab:initial_simulation_setting} are prescribed case-dependent simulation horizons. They are chosen to allow the interaction to develop sufficiently within each scenario. For all cases, \(t_f\) is fixed, so the problem considered in this study is a fixed-terminal-time formulation.

\begin{figure*}[!t]
    \centering

    \makebox[\textwidth][c]{
    %--- Image left ---
    \begin{minipage}[t]{0.45\textwidth}
         \centering
        \includegraphics[width=\linewidth]{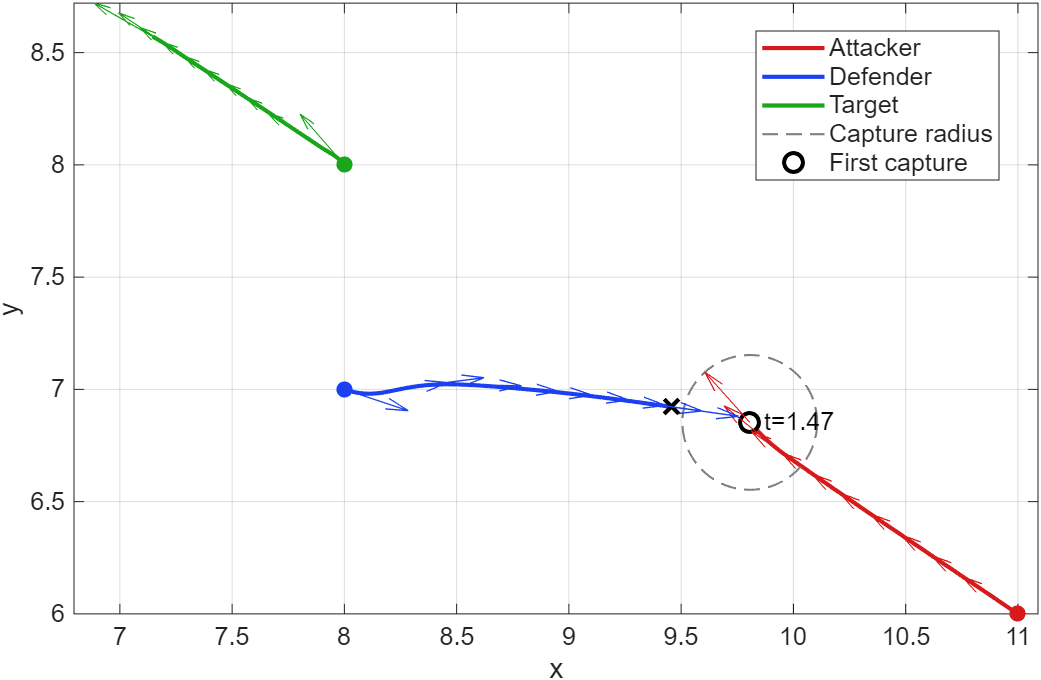}        
        {\footnotesize (a) Trajectories obtained by D-gap penalty method for case 1}      
        \label{fig:traj_case1_Dgap} 
    \end{minipage}
    \hfill
          
    %--- Image right---
    \begin{minipage}[t]{0.45\textwidth}
        \centering
        \includegraphics[width=\linewidth]{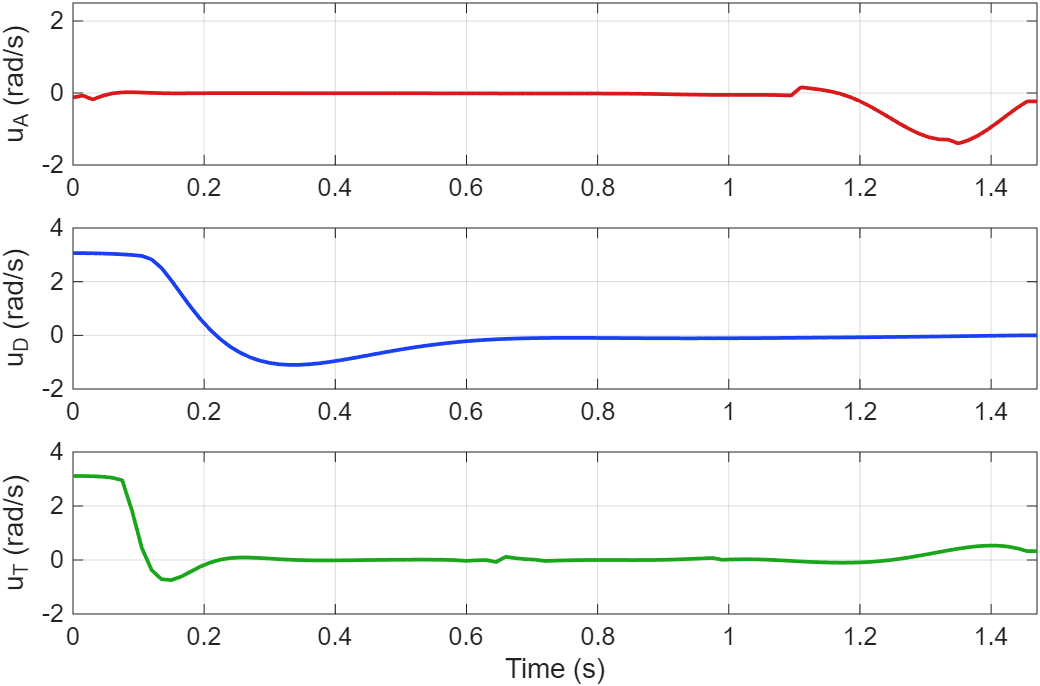}        
        {\footnotesize (b) Controls obtained by D-gap penalty method for case 1} 
        \label{fig:control_case1_Dgap}
         \end{minipage}
    }
    \par\smallskip  
    \caption{Trajectory of case 1 obtained using the D-gap penalty method, 
             where $g_{DT}$ is inactive, resulting in the defender 
             successfully intercepting the attacker: (a) trajectories, (b) controls.}
    \label{fig:DGap_case1}
   
\end{figure*}

\begin{figure*}[!t]
    \centering
    \makebox[\textwidth][c]{
    %--- Image left ---
    \begin{minipage}[t]{0.45\textwidth}
        \centering
        \includegraphics[width=\linewidth]{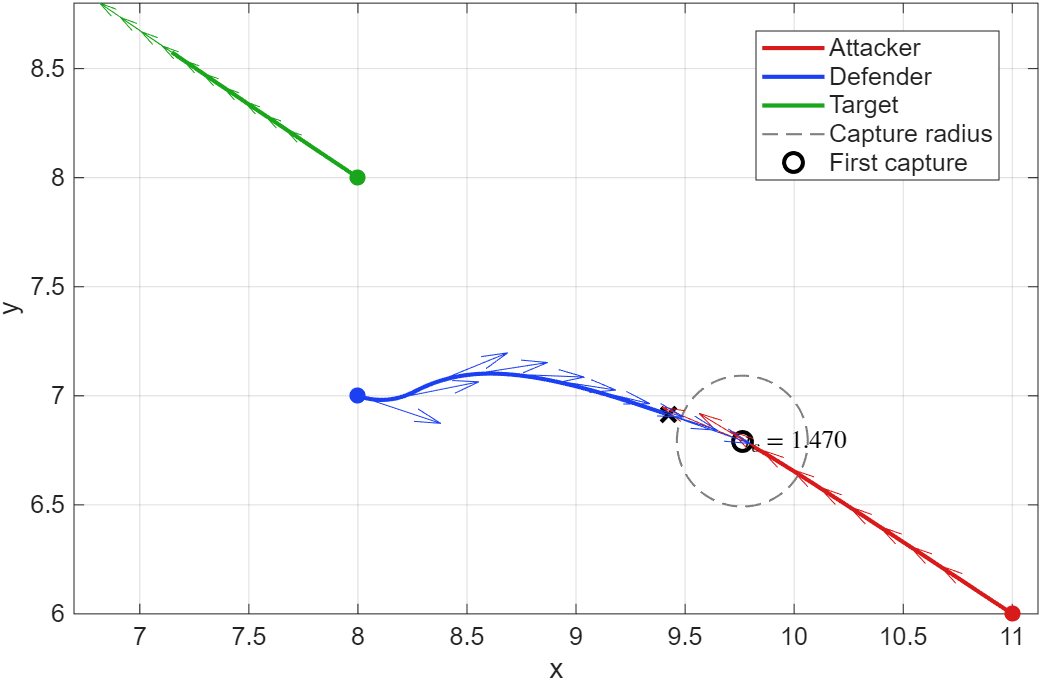}
        {\footnotesize (a) Trajectories obtained by IBR method for case 1} 
        \label{fig:traj_case1_IBR}
    \end{minipage}
    
    \hfill
    
    %--- Image right ---
    \begin{minipage}[t]{0.45\textwidth}
        \centering
        \includegraphics[width=\linewidth]{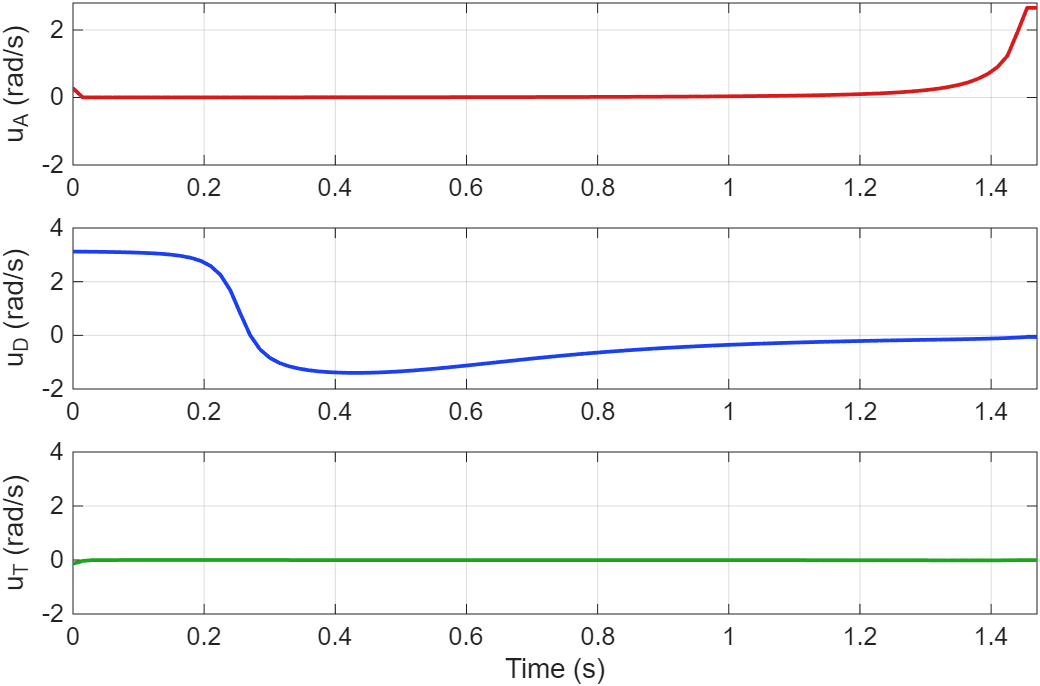}
        {\footnotesize (b) Controls obtained by IBR method for case 1} 
        \label{fig:control_case1_IBR}
    \end{minipage}    
    }
    \par\smallskip
    \caption{Trajectory of case 1 obtained using the IBR method, 
             where $g_{DT}$ is inactive, resulting in the defender 
             successfully intercepting the attacker: (a) trajectories, (b) controls.}
    \label{fig:IBR_case1}
\end{figure*}

Figures \ref{fig:DGap_case1}(a) and \ref{fig:IBR_case1}(a) show the trajectories generated by the D-gap and IBR methods for case 1, respectively. Both methods produce the same terminal outcome, with the game terminating at $t = 1.47$ \textit{s} due to defender-attacker interception, rather than attacker-target capture. However, the defender trajectories are not identical. In the D-gap solution, the defender follows a relatively direct and smooth interception path toward the attacker, with only a small lateral correction near the capture region. In contrast, the IBR solution shows a more curved defender trajectory, with a noticeable upward deviation before converging to the interception point. 

The control histories in Figures \ref{fig:DGap_case1}(b) and \ref{fig:IBR_case1}(b) show that the defender is the dominant maneuvering agent in both methods. The defender control $u_D$ exhibits a large initial positive command followed by a negative turning phase and a gradual recovery toward zero. The differences appear in the attacker control $u_A$. The D-gap penalty method yields a relatively smooth terminal correction in $u_A$, whereas the IBR method produces a sharper terminal increase in $u_A$, reaching approximately $3$ rad/\textit{s} near terminal time. 
The target control $u_T$ generated by the D-gap is initially active, switches rapidly from a positive value to a negative value, and then converges close to zero with small corrections. By contrast, the IBR solution gives \(u_T \approx 0\) over the entire horizon, meaning that the target motion is essentially passive in this case.
Overall, both methods yield the same interception outcome, but the D-gap penalty method produces smoother, more coordinated control histories, whereas the IBR method shows more reactive, abrupt terminal control adjustments.

% Table 1 (initial game setting)
\begin{table*}[!b]%
\centering%
\caption{Initial simulation settings for the proposed TAD game.%
\label{tab:initial_simulation_setting}}%
\Large
\begin{tabular*}{\textwidth}
{@{\extracolsep{\fill}}ccccc@{\extracolsep{\fill}}}
\toprule
\textbf{Case}
    & $\boldsymbol{t_f}$
    & \multicolumn{3}{c}{%
        \textbf{Initial states} $\boldsymbol{(p_x,p_y,\phi)}$} \\
\cmidrule(lr){3-5}
    & & $\boldsymbol{x_A(0)}$
    & $\boldsymbol{x_D(0)}$
    & $\boldsymbol{x_T(0)}$ \\
\midrule
1 & $1.5$ & $(11,6,2.5)$ & $(8,7,-0.3)$ & $(8,8,2.5)$ \\
2 & $1.9$ & $(-2.0,0.0,0.03)$ & $(2,0,3.14)$ & $(1.4,0.1,0.16)$ \\
3 & $1.7$ & $(-3.0,-2.0,0.55)$ & $(0,0,-2.55)$ & $(-0.4,-0.4,0.4)$ \\
4 & $1.45$ & $(2.5,0,1.69)$ & $(2,3,1.52)$ & $(2.2,2.5,-1.40)$ \\
5 & $1.3$ & $(1,1,0.78)$ & $(1.5,4,-1.73)$ & $(1.5,1.5,0.41)$ \\
6 & $2.1$ & $(0,1,1.37)$ & $(4,6,-2.25)$ & $(0.2,2,1.69)$ \\
\bottomrule
\end{tabular*}
\end{table*}

%Responses Case 1 DGap

%Responses Case 1 IBR

% Table 2 Computation comparison
\begin{table*}[!b]
\centering
\caption{Comparison of computation time, terminal interagent distances, ($g_{AT}(t_f)$, $g_{AD}(t_f)$, and $g_{DT}(t_f)$),
at the final time for the D-gap and IBR methods, and the game results.}
\label{tab:compare_comput_time}
\Large
\begin{tabular*}{\textwidth}
{@{\extracolsep{\fill}}cccccccccc@{\extracolsep{\fill}}}
\toprule
\multirow{2}{*}{\textbf{Case}} &
\multicolumn{2}{c}{\textbf{Computation Time (s)}} &
\multicolumn{2}{c}{\textbf{$g_{AT}(t_f)$}} &
\multicolumn{2}{c}{\textbf{$g_{AD}(t_f)$}} &
\multicolumn{2}{c}{\textbf{$-g_{DT}(t_f)$}} &
\multirow{2}{*}{\textbf{Game result}}\\
\cmidrule(lr){2-3}
\cmidrule(lr){4-5} \cmidrule(lr){6-7}
\cmidrule(lr){8-9}
&
\textbf{D-gap} &
\textbf{IBR} &
\textbf{D-gap} &
\textbf{IBR} &
\textbf{D-gap} &
\textbf{IBR} &
\textbf{D-gap} & 
\textbf{IBR}  &  \\
\midrule
1 & 1.2 & 3.56 & 2.85 & 2.86 & 0 & 0 & 2.57 & 2.57  & D intercepts A \\
2 & 1.34 & 10.6 & 2.53 & 2.54 & 0 & 0 & 2.24 & 2.25 & D intercepts A \\
3 & 1.45 & 13.1 & 2.15 & 2.22 & 0 & 0 & 2.44 & 1.95 & D intercepts A \\
4 & 1.35 & 7.97 & 1.82 & 1.85 & 0 & 0 & 1.53 & 1.57 & D intercepts A \\
5 & 1.35 & 7.34 & 0 & 0 & 0.45 & 0.55 & 0.35 & 0.39 & A captures T \\
6 & 3.1 & 6.5 & 0 & 0 & 2.22 & 2.44 & 1.96 & 2.14 & A captures T \\
\bottomrule
\end{tabular*}
\end{table*}

Table \ref{tab:compare_comput_time} shows a comparison of computation time and terminal capture conditions for six different cases. The average computation time of the D-gap method is $1.63$ \textit{s}, whereas the IBR method requires $8.17$ \textit{s}. On average, the D-gap method reduces computation time by approximately 80\%. Compared with the IBR method, the D-gap method is significantly more computationally efficient. For cases $1-4$ in Table \ref{tab:compare_comput_time}, both methods produce nearly identical terminal relative distance values.
In particular, $g_{AD}(t_f)$ is zero in cases $1-4$, indicating that the defender successfully intercepts the attacker. 
At the same time, the positive values of $g_{AT}(t_f)$ and $g_{DT}(t_f)$ indicate that there is no attacker-target capture and no defender-target collision at terminal time.
These results demonstrate that the D-gap formulation can achieve the same interception outcome as IBR with substantially reduced computational cost. 
In cases 5 and 6, the terminal value $g_{AT}(t_f)=0$ for both methods confirms that the attacker successfully captures the target.
For example, in case 5, $g_{AD}(t_f)$ and $g_{DT}(t_f)$ remain positive, with values of $0.45$ and $0.35$ for D-gap, and $0.55$ and $0.39$ for IBR.
This means that the defender does not intercept the attacker, and the defender-target shared constraint is not active at the terminal time. Hence, although all agents are located in a relatively close terminal configuration, only the attacker–target capture boundary is reached.

%Responses Case 4 DGap
\begin{figure*}[!t]
    \centering
    \makebox[\textwidth][c]{
    %--- Image left ---
    \begin{minipage}[t]{0.45\textwidth}
        \centering
        \includegraphics[width=\linewidth]{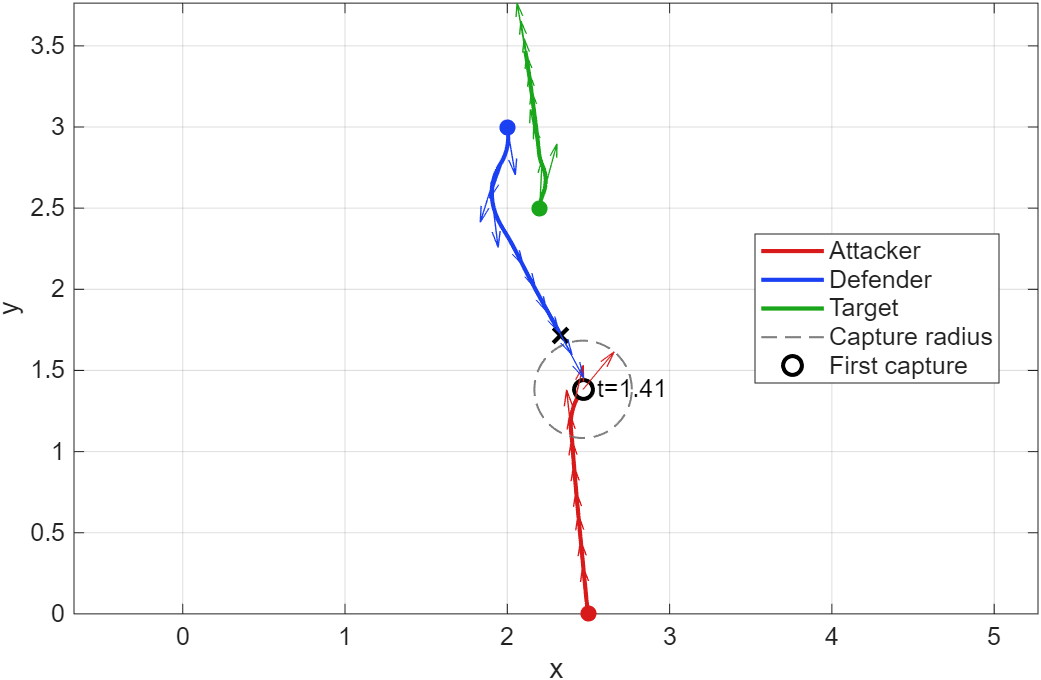}
        {\footnotesize (a) Trajectories obtained by D-gap penalty method for case 4} \nonumber 
        \label{fig:traj_case4_Dgap}
    \end{minipage}
    
    \hfill
    
    %--- Image right ---
    \begin{minipage}[t]{0.45\textwidth}
        \centering
        \includegraphics[width=\linewidth]{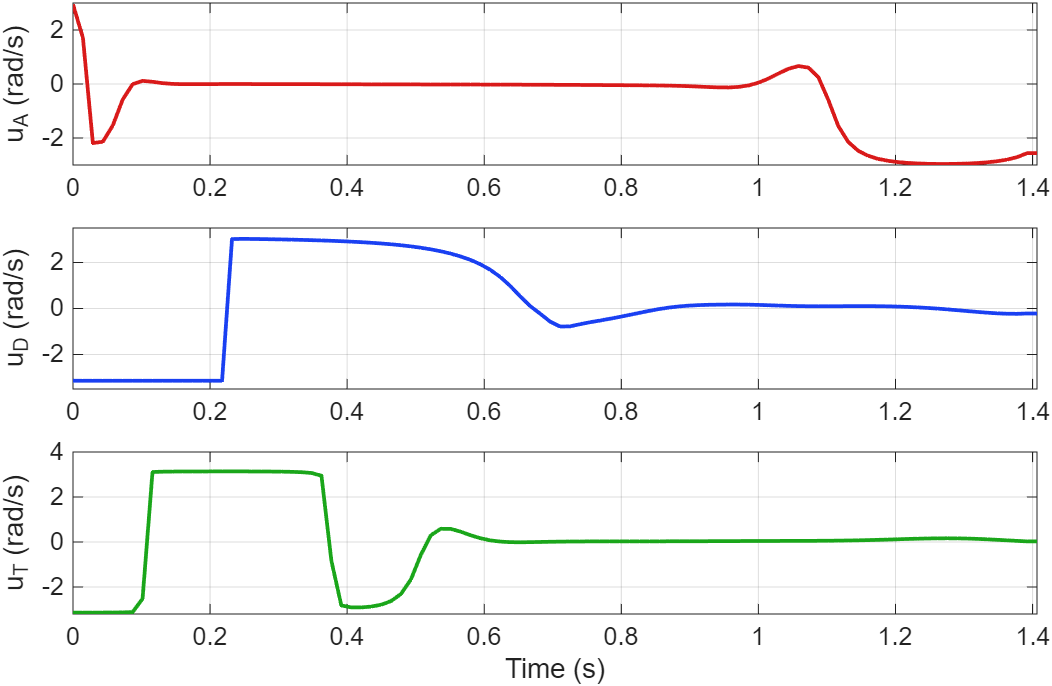}
        {\footnotesize (b) Controls obtained by D-gap penalty method for case 4} \nonumber 
        \label{fig:control_case4_Dgap}
    \end{minipage}    
    }
    \par\smallskip
    \caption{Trajectory of case 4 obtained using the D-gap penalty method, 
             where $g_{DT}$ is active, resulting in the defender 
             successfully intercepting the attacker while avoiding collision with target: (a) trajectories, (b) controls.}
    \label{fig:DGap_case4}
\end{figure*}

%Responses Case 4 IBR
\begin{figure*}[!t]
    \centering
    \makebox[\textwidth][c]{
    %--- Image upper ---
    \begin{minipage}[t]{0.45\textwidth}
        \centering
        \includegraphics[width=\linewidth]{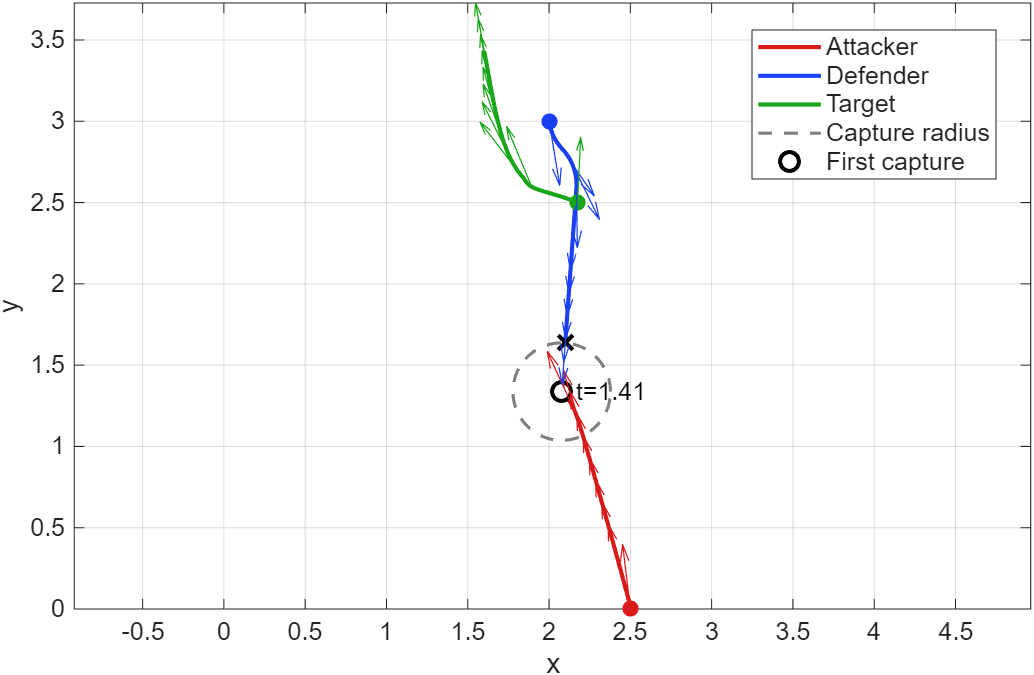}
        {\footnotesize (a) Trajectories obtained by IBR method for case 4}
        \label{fig:traj_case4_IBR}
    \end{minipage}
    
    \hfill
    
    %--- Image bottom ---
    \begin{minipage}[t]{0.45\textwidth}
        \centering
        \includegraphics[width=\linewidth]{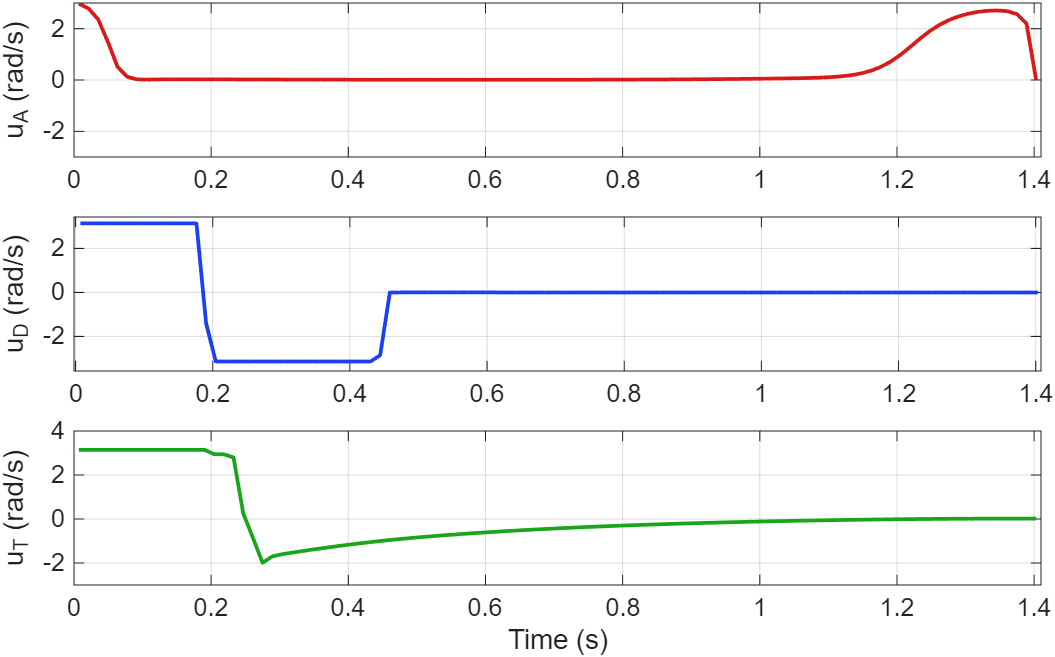}
        {\footnotesize (b) Controls obtained by IBR method for case 4}
        \label{fig:control_case4_IBR}
    \end{minipage} 
    }
    \par\smallskip
    \caption{Trajectory of case 4 obtained using the IBR method, 
             where $g_{DT}$ is active, resulting in the defender 
             successfully intercepting the attacker while avoiding collision with target: (a) trajectories, (b) controls.}
    \label{fig:IBR_case4}
\end{figure*}

Figures \ref{fig:DGap_case4}(a) and \ref{fig:IBR_case4}(a) compare the trajectories obtained using the D-gap and IBR methods for case 4. Although both methods produce a successful defender-attacker interception at approximately $t=1.41$ \textit{s}, the resulting trajectories exhibit different transient behaviors. At the beginning, the defender is located close to the target, causing the shared constraint $g_{DT} \leq 0$ to become active or nearly active. This active shared constraint forces the defender and target to coordinate their motions to maintain the required minimum separation distance ($r_{\text{col}}$), thereby restricting their feasible trajectories.
In the IBR solution in Figure \ref{fig:IBR_case4}(a), the defender moves more directly and reactively toward the attacker, while the target performs a stronger evasive maneuver with a noticeable lateral displacement, reflecting the sequential best-response nature of the method. In contrast, the D-gap method (Figure \ref{fig:DGap_case4}(a)) yields smoother and more regularized trajectories: the attacker follows a nearly vertical path toward the capture region, and the defender approaches with a gradual directional adjustment while simultaneously maintaining separation from the target. This behavior arises from the D-gap formulation, which enforces the coupled equilibrium conditions and shared constraints simultaneously. Consequently, the defender and target coordinate their motion over the horizon, producing smoother collision-avoidance trajectories and improved numerical regularity.

Figures \ref{fig:DGap_case4}(b) and \ref{fig:IBR_case4}(b) show the control histories generated by both methods. In the D-gap solution (Figure \ref{fig:DGap_case4}(b)), \(u_T\) first moves rapidly from the lower bound to the upper bound and remains there for a short interval. It then switches back to the lower bound at approximately \(t=0.4\) \textit{s}, followed by a brief transient oscillation before converging close to zero.
This behavior suggests that the target is simultaneously balancing two competing objectives: escaping from the attacker and maintaining the minimum separation from the nearby defender due to the active shared constraint. While the defender's control $u_D$ shows a large positive turn, then a negative correction before stabilization toward zero, indicating continuous adjustment between intercepting the attacker and avoiding collision with the target.
In contrast, the IBR solution in  Figure \ref{fig:IBR_case4}(b), produces much smoother target control. 
The target control \(u_T\) starts with a large positive turning rate, then switches to a negative value around \(t \approx 0.25\) s, before gradually converging toward zero. This gradual convergence indicates that, after the initial avoidance/escape maneuver, the target follows a smoother trajectory with smaller steering corrections.
The defender's control $u_D$ exhibits one large correction around $t=0.2$ \textit{s} and then gradual convergence, indicating the defender computes a feasible interception path once and then follows it, rather than continuously negotiating the shared constraint. Thus, the collision-avoidance interaction is treated as static feasibility conditions during each best-response iteration.
Consequently, the D-gap controls exhibit more pronounced corrective maneuvers, whereas the IBR controls appear less responsive to the shared constraint and adhere to smoother trajectories.

% Tabel 3
\begin{table*}[!b]
\centering
\caption{Performance comparison of D-gap and IBR methods in terms of first-order stationarity residual ($R_{opt,i}$), terminal constraint accuracy ($R_{term}$), and shared constraint values ($|g_{DT}|$) and status.}
\label{tab:compare_accuracy}
\resizebox{\textwidth}{!}{%
\begin{tabular}{c ccc ccc cc cc cc c}
\toprule
\multirow{3}{*}{\textbf{Case}} &
\multicolumn{6}{c}{\textbf{$R_{opt,i}$}} &
\multicolumn{2}{c}{\textbf{$R_{term}$}} &
\multicolumn{2}{c}{\textbf{$|g_{DT}|$}} &
\multicolumn{2}{c}{\textbf{$\mu_{DT}$}} &
\multirow{3}{*}{\makecell{\textbf{Shared constraint} \\ \textbf{ status}}} \\
\cmidrule(lr){2-4} \cmidrule(lr){5-7} \cmidrule(lr){8-9} \cmidrule(lr){10-11} \cmidrule(lr){12-13}
& \multicolumn{3}{c}{\textbf{D-gap}} &
  \multicolumn{3}{c}{\textbf{IBR}} &
  \multirow{2}{*}{\textbf{D-gap}} &
  \multirow{2}{*}{\textbf{IBR}} &
  \multirow{2}{*}{\textbf{D-gap}} &
  \multirow{2}{*}{\textbf{IBR}} &
  \multirow{2}{*}{\textbf{D-gap}} &
  \multirow{2}{*}{\textbf{IBR}} &\\
\cmidrule(lr){2-4} \cmidrule(lr){5-7}
& $R_{opt,A}$ & $R_{opt,T}$ & $R_{opt,D}$
& $R_{opt,A}$ & $R_{opt,T}$ & $R_{opt,D}$
& & & & & & & \\
\midrule
1 & 1.76e-10 & 3.39e-12 & 5.91e-10 & 3.79e-05 & 3.37e-06 & 1.95e-07 & 3.50e-11 & 3.29e-05 & 7.00e-01 & 7.00e-01 & 3.36e-05 & 1.30e-05 & inactive \\
2 & 3.53e-05 & 5.77e-05 & 1.88e-05 & 8.00e-04 & 1.52e-04 & 7.61e-04 & 1.10e-07 & 7.30e-07 & 1.11e-06 & 1.15e-04 & 3.10e-03 & 1.43e-03 & active \\
3 & 4.51e-07 & 5.97e-06 & 1.42e-06 & 3.901e-05 & 2.126e-06 & 3.176e-05 & 9.98e-09 & 8.63e-05 & 8.45e-07 & 1.75e-04 & 3.03e-03 & 1.38e-03 & active \\
4 & 9.52e-06 & 7.94e-07 & 9.56e-06 & 5.882e-06 & 7.250e-02 & 1.617e-06 & 3.91e-07 & 1.58e-05 & 1.46e-06 & 1.14e-05 & 4.68e-03 & 5.25e-03 & active \\
5 & 3.11e-05 & 5.26e-06 & 3.01e-05 & 7.86e-04 & 1.10e-05 & 2.27e-05 & 2.34e-07 & 1.17e-05 & 3.10e-01 & 3.95e-01 & 3.76e-05 & 2.79e-05 & inactive\\
6 & 1.24e-07 & 1.27e-07 & 2.94e-09 & 3.09e-05 & 4.82e-05 & 1.54e-06 & 1.83e-09 & 1.01e-04	& 1.96 & 2.14 & 1.39e-05 & 4.50e-05 & inactive\\
\bottomrule
\end{tabular}}
\end{table*}

\subsection{Solution accuracy}
Since the D-gap method enforces shared constraints via penalization in the objective function, while the IBR method enforces them explicitly, internal optimality measures such as aggregate KKT residuals are not directly comparable between the two methods. Therefore, solution accuracy is assessed using formulation-independent residual metrics, including the stationarity residual ($R_{opt, i}$) which evaluates first-order optimality for each agent, and the terminal residual ($R_{term}$) that quantifies the accuracy of the first-capture terminal condition.
In addition, the active-set status of the shared constraint must be evaluated because it reveals whether the shared constraint contributes to the equilibrium structure of the solution. In a constrained OCP, an active constraint with a positive multiplier directly enters the stationarity condition and therefore influences the optimal response of the agents. Thus, active-set evaluation is necessary to determine whether the shared constraint is only satisfied as a feasibility condition or whether it actively shapes the resulting trajectories and controls.

Let $\omega_i$ collect all decision variables associated with agent $i$. Then, the metrics of $R_{opt, i}$ and $R_{term}$ are defined as follows:
\begin{subequations}
\begin{align}
    & R_{opt, i} = || \nabla_{\omega_i}J_i + \nabla_{\omega_i}f_i^T \lambda_i + \nabla_{\omega_i} g_{DT}^T \bar{\mu}||, \\
    & R_{term} = |\psi(t_f)|, \\
    & |g_{DT}| \leq \varepsilon_g, \: \mu_{DT} > \varepsilon_\mu. \label{eq:active-status}
\end{align}      
\end{subequations}
For D-gap, $R_{opt}$, is computed from the simultaneous NLP stationarity condition, including the effective multiplier generated by the D-gap penalty gradient
\( \bar{\mu} = \nabla_{g_{DT}} \varphi_{DT}^{ab}(\mu_{DT}, g_{DT})\), and \( \omega_i := \text{col}(x_i, u_i,\lambda_i, \sigma_i^-, \mu_i) \) represents the decision vector.
For IBR, the decision vector is \( \omega_i := \text{col}(x_i, u_i,\lambda_i, l_i) \) and the $R_{opt}$ is computed as the maximum KKT residual among the best-response OCPs. Therefore, its contribution to the stationarity condition is represented by the KKT multiplier $\bar{\mu}=\mu_{DT,i}^{IBR}$ returned by the solver for the corresponding best-response problem.

A solution is considered numerically converged when all residuals fall below prescribed tolerances: $\varepsilon_{opt}=10^{-3}$, $\varepsilon_{term}=10^{-3}$. 
The shared constraint is considered active if condition \eqref{eq:active-status} holds within tolerance $\varepsilon_{g}=10^{-3}$ and $\varepsilon_{\mu}=10^{-4}$. This condition indicates that the defender-target distance lies on the shared-constraint boundary and that the constraint contributes to the optimality condition. By contrast, if $|g_{DT}|$ is small but $\mu_{DT}$ is also close to zero, the constraint may only be geometrically close to the boundary without significantly affecting the optimal response. In the IBR implementation, the shared-constraint multiplier is obtained locally from the best-response OCP. Since the defender is solved last in the IBR iteration, \(\mu_{DT|D}\) is used for reporting the active-set status in Table \ref{tab:compare_accuracy}.

The D-gap and IBR methods were evaluated under six cases with identical game and solver settings, where each case is distinguished solely by its initial position configuration. The results in Table \ref{tab:compare_accuracy} summarize the first-order stationarity residuals, terminal first-capture accuracy, and shared constraint values to assess the numerical satisfaction of the optimality and active-set conditions. 

For the D-gap method, the first-order stationarity residuals $R_{opt, i}$ are very small, ranging approximately from $10^{-12}$ to $10^{-7}$. These values are below the prescribed tolerance $\varepsilon_{\mathrm{opt}}=10^{-3}$, indicating that the computed D-gap solution satisfies the discretized first-order necessary conditions of the penalized reformulation with high numerical accuracy.
In contrast, the IBR method produces larger residuals, ranging from approximately $10^{-7}$ to $10^{-2}$. In particular, the residuals in case 4 are of order $10^{-2}$, which exceeds the prescribed tolerance $\varepsilon_{\mathrm{opt}}=10^{-3}$. Hence, while IBR provides feasible best-response trajectories in several cases, its first-order residuals are less consistent than those obtained by the D-gap method under the tested settings.

For the terminal residuals ($R_{term}$), the D-gap method obtains on the order of $10^{-11}$ to $10^{-7}$, indicating that the OR-type first-capture condition \eqref{eq:TAD_terminal_cons} is enforced with high numerical precision. 
In contrast, the IBR method produces significantly larger terminal residuals, typically in the range of $10^{-7}-10^{-4}$. 
Overall, the D-gap approach more strictly enforces terminal capture logic and shared feasibility.

The activation status of the shared defender-target constraint was evaluated using the absolute value of $|g_{DT}|$ as shown in Table \ref{tab:compare_accuracy}. Using $\varepsilon_g = 10^{-3}$, the D-gap penalty method identifies the shared constraint as active in cases 2–4. In these cases, the geometric residuals are very close to zero with 
$|g_{DT}|$ values of $1.11 \times 10^{-6}, 8.45 \times 10{-7}$, and $1.46 \times 10^{-6}$, respectively.
The IBR method also detects active shared constraints in cases 2-4, with residuals of $1.15 \times 10^{-4}$, $1.75$ $\times$ $10^{-4}$ and 1.14 $\times$ $10^{-5}$, respectively. 
This active-set interpretation is further supported by the corresponding multiplier values $\mu_{DT}$. In cases 2--4, the D-gap and IBR methods generated multipliers approximately $10^{-3}$, indicating that the shared constraint has a stronger role in shaping the trajectories.
For cases 1, 5, and 6, both methods yield relatively large values of $|g_{DT}|$ and small values of multiplier $\mu_{DT}$, suggesting that the shared constraint is weakly influential or inactive in those scenarios.

\section{Conclusions}\label{sec6}

This paper proposed a D-gap penalty-based method for solving the noncooperative multi-agent generalized Nash differential game (GNDG) problem with control constraints and shared-state constraints. 
A general multi-agent GNDG problem is formulated together with a systematic numerical solution procedure. 
The proposed penalty approach penalizes the residual of the complementarity conditions associated with control and shared constraints in a new objective function via the D-gap function, resulting in a nonlinear programming (NLP) problem that existing NLP solvers can solve.
We applied the proposed method to the target-attacker-defender (TAD) differential game with shared constraints and 
provided technical guidance for constructing suitable initial guesses.
The proposed initialization strategy is designed to generate informative seeded trajectories that reflect the expected escape, pursuit, and interception behavior of the target, attacker, and defender, respectively.
The proposed method offers significant advantages over the IBR method, including consistently reducing the optimality residual below the prescribed tolerance, strictly and accurately enforcing the terminal capture condition and shared constraint, and improving computational efficiency. Therefore, the D-gap penalty-based method is a promising approach to solving GNDGs practically. Future research will focus on enhancing the computational performance, and extending practical applicability to more complex game scenarios remains an important direction.

%\backmatter
\bmsubsection*{Author Contributions}

\textbf{Feni Isdaryani}: conceptualization, investigation, software, visualization, writing $-$ original draft preparation, writing $-$ review, and editing. \textbf{Kangyu Lin}: methodology, supervision, writing $-$ review, and editing. \textbf{Toshiyuki Ohtsuka}: supervision, writing $-$ review, editing, and funding acquisition.

\bmsubsection*{Funding}
This work was supported in part by JSPS KAKENHI Grant Numbers JP22H01510 and JP23K22780. The author, Feni Isdaryani, has received funding from the LPDP scholarship under Grant Number 202307220116760.

\bmsubsection*{Conflicts of Interest}

The authors declare no conflicts of interest.

\bmsubsection*{Data Availability Statement}

The data that support the findings of this study are available on request from the corresponding author, Feni Isdaryani, upon reasonable request.

\bibliography{References}

\appendix

\bmsection{Path inequality of the minimum principle implies complementarity constraint} \label{app1}
\vspace*{5pt}

Consider agent $i$'s OCP with a shared inequality constraint that is written in \eqref{eq:GNEP_g}, and assume $g$ is continuously differentiable in $(x_i, u_i)$. Let $(x_i^*(\cdot), u_i^*(\cdot))$ be a locally optimal solution (with $u_{-i}(\cdot)$ fixed in the best-response subproblem). Define the constraint function
\begin{equation} \label{eq:App_1}
\Theta(t) = -g(t, x_i(t), x_{-i}(t), u_i(t), u_{-i}(t)) \geq 0.
\end{equation}
Take a feasible perturbation $u_i^{\epsilon}(t)=u_i^*(t) + \epsilon \delta u_i(t)$  with $\epsilon > 0$ small and let $x_i^{\epsilon}(\cdot)$ be the corresponding state. Linearizing the inequality at $(x_i^*, u_i^*)$ yields 
\begin{align}
  \Theta(t, x_i^{\epsilon}(t), u_i^{\epsilon}(t), x_{-i}(t), u_{-i}(t)) = & \Theta(t,x_i^*(t), u_i^*(t),x_{-i}(t), u_{-i}(t))
   + \epsilon \big( \nabla_{x_i} \Theta(t,x_i^*(t), u_i^*(t),x_{-i}(t),u_{-i}(t))^T \delta x_i(t) \nonumber \\
   & + \nabla_{u_i}\Theta(t,x_i^*(t), u_i^*(t),x_{-i}(t),u_{-i}(t))^T \delta u_i(t) \big) + o(\epsilon). 
\end{align} \label{eq:App_2}

Thus, the feasibility $\Theta(\cdot) \geq 0$ for all sufficiently small $\epsilon > 0$ implies the one-sided (first-order) feasibility condition whenever a constraint is active
\begin{equation}
     \Theta(t,x_i^*(t), u_i^*(t),x_{-i}(t),u_{-i}(t)) = 0 \implies \nabla_{x_i}\Theta(t)^T \delta x_i (t) 
    + \nabla_{u_i} \Theta(t)^T \delta u_i(t) \geq 0, \forall t. \label{eq:App_3}
\end{equation}  

In the minimum principle, the constraint is incorporated via a time-varying Lagrange multiplier $\mu_i(t) \geq 0$ and the augmented Hamiltonian \eqref{eq:Hamiltonian}. Choosing the adjoint $\lambda_i(\cdot)$ to satisfy the adjoint dynamics removes the $\delta x_i$-terms, yielding a first-order optimality condition over the cone of admissible variations characterized by \eqref{eq:App_3}.
Under a standard constraint qualification for the active constraint, this point-wise variational inequality is equivalent to the existence of a measurable Lagrange multiplier $\mu_i(t) \geq 0$ such that the stationarity conditions hold with the augmented Hamiltonian \eqref{eq:Hamiltonian}.

Since the multiplier arises from the active constraint cone, it can be nonzero only when the constraint is active. If $\Theta(t,x_i^*(t), u_i^*(t),x_{-i}(t),u_{-i}(t)) > 0$, then the constraint is inactive and does not enter the normal cone at time $t$, hence $\mu_i (t)=0$ almost everywhere on that set \cite{Filip_2018}. Conversely, when $\mu_i(t) >0$, the constraint must be active, i.e., $\Theta(t, \cdot)=0$ (equivalently $g(t,\cdot)=0$). These implications are exactly summarized by the complementarity condition in equation \eqref{eq:CC_3}.

\end{document}